\documentclass[11pt,a4paper,reqno]{amsart}
\usepackage[T1]{fontenc}
\usepackage{lmodern}
\usepackage[width=150mm,height=232mm,centering,headheight=14pt,headsep=8mm]{geometry}
\usepackage{amsmath,amssymb,amsthm}
\usepackage[all]{xy}
\usepackage[expansion=false]{microtype}
\usepackage[hidelinks,bookmarksnumbered]{hyperref}
\hypersetup{pdftitle={Existence and a dimension bound for singular support in mixed characteristic}}
\allowdisplaybreaks[1]
\theoremstyle{plain}
\newtheorem{theorem}{Theorem}

\newtheorem{lemma}{Lemma}[section]

\newtheorem{proposition}[lemma]{Proposition}
\newtheorem{corollary}[lemma]{Corollary}

\theoremstyle{definition}
\newtheorem{definition}[lemma]{Definition}

\theoremstyle{remark}
\newtheorem{remark}[lemma]{Remark}

\numberwithin{equation}{section}
\DeclareMathOperator{\Spec}{Spec}
\DeclareMathOperator{\SSupp}{SS}
\DeclareMathOperator{\Supp}{Supp}
\DeclareMathOperator{\Gr}{Gr}
\DeclareMathOperator{\Frac}{Frac}
\DeclareMathOperator{\Hom}{Hom}
\DeclareMathOperator{\chform}{char}
\newcommand{\F}{\mathcal F}
\newcommand{\G}{\mathcal G}
\newcommand{\Z}{\mathbb{Z}}
\newcommand{\LL}{\mathcal L}
\newcommand{\OO}{\mathcal O}

\newcommand{\Rad}{\mathcal R}
\newcommand{\A}{\mathbf A}
\newcommand{\PP}{\mathbf P}
\newcommand{\Fp}{\mathbb F_p}
\newcommand{\R}{\mathrm R}
\newcommand{\m}{\mathfrak m}
\newcommand{\sh}{\mathrm{sh}}
\newcommand{\red}{\mathrm{red}}
\newcommand{\nv}{\mathrm{nv}}

\newcommand{\iso}{\xrightarrow{\sim}}
\newcommand{\pSS}{\PP\SSupp}

\usepackage{xcolor}

\newif\ifshowcomments
\showcommentstrue

\title[Singular support in mixed characteristic]
  {Existence and a dimension bound for singular support in mixed characteristic}
  
\author[R. Ooe]{Ryosuke Ooe}
\address{Graduate School of Mathematical Sciences,
The University of Tokyo,
3-8-1 Komaba, Meguro-ku, Tokyo, 153-8914, Japan}
\email{ooe-ryosuke075@g.ecc.u-tokyo.ac.jp}

\author[D. Takeuchi]{Daichi Takeuchi}
\address{Department of Mathematics,
Institute of Science Tokyo,
2-12-1 Ookayama, Meguro-ku, Tokyo, 152-8551, Japan}
\email{daichi.takeuchi4@gmail.com}



\date{}

\begin{document}
\begin{abstract}
We prove the existence of the singular support of a constructible complex
in the Frobenius--Witt cotangent bundle of a regular scheme under a
finiteness hypothesis on its characteristic \(p\) fibre.
For a regular scheme of finite type over a complete discrete valuation
ring of mixed characteristic with algebraically closed residue field,
we bound the dimension of each irreducible component by the dimension
of the scheme. The proof reduces transversality to hypersurface tests
and uses the Radon transform to reduce the dimension bound to a
statement about ramification at the generic points of the special fibre.
\end{abstract}
\maketitle

\section{Introduction}\label{sec:intro}

Beilinson proved that every constructible complex on a smooth variety
over a field has a singular support and that each irreducible component
of the singular support has dimension equal to that of the variety \cite{Beilinson}. In mixed characteristic,
Saito introduced a notion of microsupport in the Frobenius--Witt
cotangent bundle \cite{SS,FW}. He also constructed a saturated relative
singular support by means of the Radon transform \cite{Relative}.
We study the absolute singular support defined by transversality to
morphisms from regular schemes. 

Fix a prime \(p\). Following \cite[\S1.3]{Relative}, we consider
the following finiteness condition on a noetherian
\(\mathbb{Z}_{(p)}\)-scheme \(X\).
\begin{equation*}
  \tag{F}
  (X_{\mathbb{F}_p})_{\red}
  \text{ is of finite type over an \(F\)-finite field \(k\).}
\end{equation*}
Here a field \(k\) of characteristic \(p\) is said to be
\(F\)-finite if \([k:k^p]<\infty\).

For a \(\mathbb{Z}_{(p)}\)-scheme \(X\), Saito introduced the
notion of Frobenius--Witt (FW) derivations and defined the sheaf
of FW-differentials \(F\Omega^1_X\) as a quasi-coherent
\(\mathcal{O}_{X_{\mathbb{F}_p}}\)-module \cite{FW}.

He showed that if \(X\) is regular noetherian and satisfies~(F),
then \(F\Omega^1_X\) is locally free of finite rank. More precisely, if \([k:k^p]=p^r\), then at every closed point
\(x\) of \(X_{\mathbb F_p}\) we have
\[
 \operatorname{rank}_x F\Omega^1_X=\dim\OO_{X,x}+r
\]
by \cite[Theorem~3.4(2)]{FW}.
In particular, if \(k\) is perfect, its rank is equal to the dimension of \(X\).

Let \(X\) be a regular noetherian \(\mathbb{Z}_{(p)}\)-scheme
satisfying~(F). Following Saito \cite{SS,Relative}, we define
the \emph{Frobenius--Witt cotangent bundle} of \(X\) to be
the vector bundle associated with \(F\Omega^1_X\), namely,
\[
 FT^\ast X :=
 \Spec_{X_{\mathbb{F}_p}}
 \bigl(\operatorname{Sym}^{\bullet}
 ((F\Omega^1_X)^\vee)\bigr).
\]

Let \(\Lambda\) be a finite field of characteristic \(\ell\ne p\).
We write \(D^b_c(X,\Lambda)\) for the bounded derived category
of \'etale \(\Lambda\)-sheaves with constructible cohomology.
We refer to its objects as \emph{constructible complexes}.

For \(\mathcal F\in D^b_c(X,\Lambda)\), we define the
\emph{singular support} \(\SSupp_X(\mathcal F)\) of \(\mathcal F\),
following \cite[Definition~3.2.1]{SS}, to be the smallest closed conical\footnote{A closed subset \(C\) of a vector bundle \(E\) is \emph{conical} if it is stable under the scalar action of
\(\mathbf G_m\) on \(E\).}
subset of \(FT^\ast X\) on which \(\mathcal F\) is microsupported, provided that such a subset exists. Our first main result gives an affirmative answer to the question of existence raised by Saito. 

\begin{theorem}[Existence]\label{thm:existence}
Let \(X\) be a regular noetherian \(\mathbb Z_{(p)}\)-scheme satisfying~(F). For every \(\F\in D^b_c(X,\Lambda)\) there is a smallest
closed conical subset of \(FT^\ast X\) on which \(\F\) is microsupported.
\end{theorem}

We denote this subset by \(\SSupp_X(\F)\), or simply by \(\SSupp(\F)\). 
For the next two theorems, let \(S=\Spec R\), where \(R\) is a complete
discrete valuation ring of mixed characteristic \((0,p)\) with
algebraically closed residue field \(k\). Denote its generic and closed
points by \(\eta\) and \(s\), respectively.

\begin{theorem}[Dimension bound]\label{thm:dimension}
Let \(X\) be a regular scheme of finite type over \(S\), of pure
dimension \(n\). For every \(\F\in D^b_c(X,\Lambda)\) and every
irreducible component \(C\) of \(\SSupp_X(\F)\), we have
\[
                           \dim C\leq n.
\]
\end{theorem}

The key ingredient in the proof of Theorem~\ref{thm:dimension}
is the following result, which relates the singular support to the characteristic forms of Saito.

\begin{theorem}\label{thm:generic}
Let \(X\) be a smooth connected scheme of finite type over \(S\),
let \(j\colon X_\eta\hookrightarrow X\) be the inclusion,
and let \(\LL\) be a locally constant constructible sheaf
on \(X_\eta\).
Let \(\xi\) be a generic point of \(X_s\) and let \(\bar\xi\)
be a geometric point over \(\xi\) with algebraically closed
residue field.

Choose a connected finite \'etale Galois cover of \(X_\eta\)
trivializing \(\LL\), and let \(G\) be its inertia group
at \(\bar\xi\), endowed with the non-logarithmic ramification
filtration of Abbes and Saito. Then
\[
 \SSupp_X(j_!\LL)_{\bar\xi}
 \subseteq
 \langle\omega(\pi)\rangle
 \cup
 \bigcup_{\substack{r>1\\
             0\ne\chi\in\Hom(\Gr^rG,\Fp)}}
 (\operatorname{im}\chform_r(\chi))^{(p)},
\]
where \(\pi\) is a uniformizer of \(R\) and
\(\chform_r\) denotes the characteristic form
of level \(r\) (see \S\ref{sub:setup}). 
Here $(\operatorname{im}\chform_r(\chi))^{(p)}$ denotes the Frobenius pullback of the line spanned by the characteristic form. 
In particular,
\[
 \dim\SSupp_X(j_!\LL)_{\bar\xi}\leq 1.
\]
\end{theorem}

\begin{remark}
In equal characteristic \(p>0\), a more precise description
of $ \SSupp_X(j_!\LL)_{\bar\xi}$ is known.
Let \(X\) be a smooth scheme over a perfect field of
characteristic \(p>0\), let \(D\subset X\) be an irreducible
divisor with generic point \(\xi\), and let
\(j\colon U=X\setminus D\hookrightarrow X\) be the inclusion.
Let \(\LL\) be a locally constant constructible sheaf on \(U\)
and write
\[
 V=\bigoplus_{r\geq 1}V^{(r)}
\]
for the slope decomposition of the corresponding local
Galois representation at \(\xi\).

After shrinking $X$ around $\xi$, we may assume that $D$ is smooth
and that the ramification of $\LL$ along $D$ is strongly
non-degenerate.
Hence, by \cite[Proposition~4.13]{CC}, we have
\[
 \SSupp_X(j_!\LL)_{\bar\xi}
 =
 T_D^\ast X|_{\bar\xi}
 \cup
 \bigcup_{\substack{r>1\\\chi\in\operatorname{Char}(V^{(r)})}}
 \operatorname{im}\chform_r(\chi),
\]
where \(\operatorname{Char}(V^{(r)})\) denotes the set of characters of $\Gr^r G$ occurring in
\(V^{(r)}\) after extending the coefficient field, and the conormal line \(T_D^\ast X|_{\bar\xi}\) is to be omitted if \(V^{(1)}=0\).

It would be interesting to know whether an analogous
description holds in mixed characteristic.
\end{remark}

\subsection*{Outline of the proofs}

In \S\ref{sec:existence}, we prove Theorem~\ref{thm:existence}.
The key observation is that, by considering a suitable hypersurface
in a projective space bundle, one can reduce the verification of
\(\F\)-transversality for a closed immersion of arbitrary
positive codimension to the case of codimension one. For a closed immersion of codimension one, the pullback
on FW-cotangent spaces has a one-dimensional kernel.
This allows us to show that the family of microsupports
of \(\F\) is closed under arbitrary intersections. 

\medskip

In \S\ref{sec:bound}, we prove Theorem~\ref{thm:dimension}
assuming Theorem~\ref{thm:generic}.
We adapt Beilinson's argument in equal characteristic
\cite{Beilinson}, which uses the Radon and Legendre transforms.
In positive characteristic, the Legendre transform relates
closed conical subsets of \(T^\ast\PP_k^m\) to those of
\(T^\ast(\PP_k^m)^\vee\), where \((\PP_k^m)^\vee\) denotes
the dual projective space.
In mixed characteristic, a difficulty arises from the presence
of a distinguished line subbundle of \(FT^\ast\PP_S^m\)
spanned by \(\omega(\pi)\).
A key observation is that removing this line subbundle on
both sides allows us to define an analogous Legendre transform
in mixed characteristic. 

After a cubic Veronese embedding, an irreducible
component violating the dimension bound would give
rise to a positive-dimensional generic fibre of the projectivized singular support of the Radon transform. We rule this out using Theorem~\ref{thm:generic}.

\medskip

Finally, in \S\ref{sec:generic}, we prove
Theorem~\ref{thm:generic}.
Since this is the most complicated and, in our view,
the most interesting part of the paper, we describe
the proof in more detail.

Let \(Y_\eta\to X_\eta\) be the Galois cover in the
statement and let \(G\) be its inertia group at \(\bar\xi\). After replacing \(X\) by an \'etale neighbourhood of
\(\bar\xi\) and choosing a suitable connected component
of the pullback, we may assume that \(Y_\eta\to X_\eta\) is a \(G\)-torsor.
Let \(Y\) be the normalization of \(X\) in \(Y_\eta\). After shrinking \(X\) around \(\xi\), we may further
assume that \(Y\) is regular and that
\[
 (Y_s)_{\red}\longrightarrow X_s
\]
is a universal homeomorphism.

Let \(V\) be the \(G\)-representation corresponding
to \(\LL\) and let \(P=G^{1+}\) be the wild inertia subgroup. Treating the tame summand \(V^P\) separately, we may assume that \(V^P=0\).
See \S\ref{sub:setup} for these reductions. 
\subsubsection*{Regularity and \(j_!\LL\)-transversality}

Let \(h\colon W\to X\) be a morphism of finite type with
\(W\) smooth over \(S\).
To understand \(\SSupp_X(j_!\LL)\) and thereby prove
Theorem~\ref{thm:generic}, we seek a sufficient condition
for \(h\) to be \(j_!\LL\)-transversal. For our purposes, the following criterion suffices. 
\begin{lemma}[{Lemma~\ref{lem:L-tr}}]\label{lem:existence-of-T}
Suppose that there exists a finite flat morphism
\(T\to W\) of \(p\)-power degree satisfying the following
conditions.
\begin{enumerate}
 \item \(T\) is smooth over \(S\).
 \item Let \(\widetilde T\) be the normalization of \(T\) in
 \(Y_\eta\times_{X_\eta}T_\eta\).
 Then \(\widetilde T\) is regular and the canonical morphism
 \[
  (\widetilde T_s)_{\red}\longrightarrow T_s
 \]
 is a universal homeomorphism.
\end{enumerate}
Then \(h\) is \(j_!\LL\)-transversal.
\end{lemma}

One of the main technical results of \S\ref{sec:generic}
gives a sufficient condition for the existence of such a
cover \(T\to W\) in terms of a closed conical subset
of \(FT^\ast X\).

\begin{proposition}\label{prop:detecting-regularity}
After shrinking \(X\) around \(\xi\), there exists
a closed conical subset \(\Sigma\subseteq FT^\ast X\)
containing \(\langle\omega(\pi)\rangle\) and satisfying the following properties.
\begin{enumerate}
 \item
 Let \(h\colon W\to X\) be a morphism of finite type
 with \(W\) regular.
 If \(h\) is \(\Sigma\)-transversal, then, locally around
 each closed point of \(W_s\), \(W\) is smooth over
 \(S\) and admits a cover \(T\to W\) as in
 Lemma~\ref{lem:existence-of-T}.
 \item
 We have
 \[
 \Sigma_{\bar\xi}\subseteq
 \langle\omega(\pi)\rangle
 \cup
 \bigcup_{\substack{r>1\\
       0\ne\chi\in\Hom(\Gr^rG,\Fp)}}
 (\operatorname{im}\chform_r(\chi))^{(p)}.
 \]
\end{enumerate}
\end{proposition}

Lemma~\ref{lem:existence-of-T} and
Proposition~\ref{prop:detecting-regularity}\textup{(1)}
show that \(j_!\LL\) is microsupported on \(\Sigma\).
Theorem~\ref{thm:generic} then follows from
Proposition~\ref{prop:detecting-regularity}\textup{(2)}. 

\subsubsection*{A regularity criterion}

Much of \S\ref{sec:generic} is devoted to the proof of
Proposition~\ref{prop:detecting-regularity}.
One of the main difficulties is to construct a cover
\(T\to W\) such that \(\widetilde T\) satisfies
condition~\textup{(2)} of Lemma~\ref{lem:existence-of-T}.

To this end, in \S\ref{subsub:Eisenstein}, we introduce
a class of finite free algebras which we call algebras
of \emph{Eisenstein type}.
Such algebras admit particularly simple local equations
and satisfy the regularity conditions we need.
Moreover, being of Eisenstein type is an open condition.

The key ingredient is Proposition~\ref{prop:localcriterion},
which gives a criterion for a normalization to be of
Eisenstein type in terms of ramification theory.
Roughly speaking, we compare the ramification of a cover
along two traits, one centred at the generic point of the special fibre and the other at a given point of
the special fibre. If the ramification is the same along these two traits,
then the normalization is of Eisenstein type at the given point.

This is where the characteristic forms come into play. Indeed, the nonvanishing of the characteristic forms after pullback provides a sufficient condition for
the ramification to remain unchanged. Combining these observations, we construct the closed conical subset \(\Sigma\) in
Proposition~\ref{prop:detecting-regularity} from the locus where the normalization fails to be of Eisenstein type. 

\subsection*{Acknowledgments}
This project began when Alexander Lai De Oliveira informed the first author of an AI-generated proof of Theorem~A. The authors thank him for allowing them to include this result in the present paper. 

The first author was  supported by JSPS KAKENHI Grant Number JP24KJ0833. The second author was supported by JSPS KAKENHI Grant Number JP25KJ0122. 

\subsection*{AI disclosure}

The main ideas underlying the proofs in this paper were
generated by ChatGPT (OpenAI, GPT-6.3 Astra), which was also used extensively in drafting and revising the manuscript.
The authors have carefully checked the proofs and reorganized the arguments to improve their clarity and readability. Each author takes full responsibility for the entire contents of this paper.

The individual contributions of the authors are as follows.

The first author verified and reorganized the proof of Theorem~A. He also wrote the first part of \S4.1, which reviews the results from ramification theory needed later in \S4.

The second author verified and reorganized the proofs of
Theorems~B and~C. He extracted Proposition~\ref{prop:detecting-regularity} from the original
AI-generated proof of Theorem~C and used it to simplify the proof. He also introduced the term ``algebra of Eisenstein type'' for a class of algebras appearing in the AI-generated proof and reorganized the relevant arguments in \S4.1. The second author also suggested that some of the assumptions
in an earlier version of Proposition~\ref{prop:localcriterion} were unnecessary. A proof of the more general statement was subsequently generated by ChatGPT.

\subsection*{Notation}

\begin{itemize}
\item
For an \(\mathbb F_p\)-scheme \(X\), we denote by \(F_X\),
or simply by \(F\), the absolute Frobenius endomorphism of \(X\).
For a morphism \(f\colon X\to Y\) of \(\mathbb F_p\)-schemes,
we write
\[
 F_{X/Y}\colon X\longrightarrow X^{(p)}
 := X\times_{Y,F_Y}Y
\]
for the relative Frobenius morphism.

\item
For a closed conical subset \(C\) of a vector bundle \(E\),
we denote by \(\PP(C)\) the image of \(C\setminus 0_E\)
under the canonical projection
\[
 E\setminus 0_E\longrightarrow \PP(E),
\]
where \(0_E\) denotes the zero section of \(E\) and
\(\PP(E)\) denotes the projective bundle of lines in \(E\).
Note that \(\PP(C)\) is a closed subset of \(\PP(E)\).

\item
Let \(S=\Spec R\) be as in Theorem~\ref{thm:dimension}
and fix a uniformizer \(\pi\) of \(R\).
For a regular scheme \(X\) of finite type over \(S\), we write
\[
 E_X:=FT^\ast X|_{X_s},\qquad E_{X,x}:=FT^\ast_x X
 \quad (x\to X_s\text{ a geometric point}).
\]
If \(X\) is smooth over \(S\), we denote by
\[
 L_X:=\langle\omega(\pi)\rangle\subseteq E_X
\]
the line subbundle spanned by the FW-differential of \(\pi\).
Note that \(L_X\) is independent of the choice of \(\pi\).
\end{itemize}

\section{Proof of Theorem~\ref{thm:existence}}\label{sec:existence}

In this section, we prove Theorem~\ref{thm:existence}. We begin by recalling some definitions and constructions. 

\subsection{Transversality}
Let \(A\) be a \(\mathbb{Z}_{(p)}\)-algebra and let \(M\)
be an \(A\)-module.
An \emph{FW-derivation} of \(A\) with values in \(M\)
is a map \(\omega\colon A\to M\) satisfying
\begin{equation}\label{eq:fw-rules}
\begin{aligned}
 \omega(ab)&=a^p\omega(b)+b^p\omega(a),\\
 \omega(a+b)&=\omega(a)+\omega(b)-C_p(a,b)\omega(p)
\end{aligned}
\end{equation}
for all \(a,b\in A\), where
\[
 C_p(x,y)=\frac{(x+y)^p-x^p-y^p}{p}\in\mathbb Z[x,y]
\]
\cite[Definition~1.1]{FW}.

The \emph{module of FW-differentials} \(F\Omega^1_A\)
of \(A\) is the \(A\)-module equipped with the universal
FW-derivation \cite[Lemma~2.1 and Definition~2.2]{FW}.
In what follows, we denote the universal FW-derivation
by \(\omega\colon A\to F\Omega^1_A\).

By \cite[Lemma~1.2(3)]{FW}, we have \(p\omega(a)=0\)
for every \(a\in A\).
Hence \(F\Omega^1_A\) is naturally an \(A/pA\)-module.
In particular, we have
\[
 \omega(a^p)=pa^{p(p-1)}\omega(a)=0.
\]

For every \(f\in A\), the canonical map
\[
 F\Omega^1_A\otimes_A A[1/f]
 \longrightarrow F\Omega^1_{A[1/f]}
\]
is an isomorphism \cite[Proposition~2.5(2)]{FW}.
Consequently, for a \(\mathbb{Z}_{(p)}\)-scheme \(X\),
the modules of FW-differentials on affine open subschemes
of \(X\) glue to form a quasi-coherent
\(\mathcal O_{X_{\mathbb F_p}}\)-module \(F\Omega^1_X\)
\cite[Lemma~4.1(1)]{FW}.

Let \(h\colon W\to X\) be a morphism of regular noetherian
\(\mathbb{Z}_{(p)}\)-schemes satisfying~(F).
We denote by \(FT^\ast X\) and \(FT^\ast W\) their respective
FW-cotangent bundles, as defined in the introduction.
By the universal property of FW-differentials, we have a
canonical morphism
\[
 h^\ast F\Omega^1_X\longrightarrow F\Omega^1_W,
\]
which induces a morphism of vector bundles on \(W_{\mathbb F_p}\)
\[
 h^\ast\colon h^\ast FT^\ast X
 \longrightarrow FT^\ast W,
 \qquad
 h^\ast FT^\ast X
 :=FT^\ast X\times_{X_{\mathbb F_p}}W_{\mathbb F_p}.
\] 

For a geometric point \(x=\Spec k(x)\) of \(X_{\mathbb F_p}\),
we write
\[
 FT^\ast_x X:=FT^\ast X\times_{X_{\mathbb F_p}}x
\]
for the fibre of \(FT^\ast X\) at \(x\), which we regard
as a \(k(x)\)-vector space.

Let $X$ be a regular noetherian $\mathbb Z_{(p)}$-scheme satisfying~(F). A \emph{test} is a separated morphism of finite type \(h:W\to X\) with \(W\) regular. For a geometric point \(w\) of \(W_{\mathbb F_p}\) with
image \(x\), write
\[
K_h(w)=\ker\bigl(FT_x^\ast X\xrightarrow{h^*} FT^\ast_wW\bigr). 
\]

For a closed conical subset \(C\subseteq FT^\ast X\), the test  is \emph{\(C\)-transversal}
at \(w\) if \(K_h(w)\cap C_x\subseteq\{0\}\).
This condition is open on \(W_{\mathbb F_p}\), since its failure locus is the
image of the closed set
\[
 \PP\bigl(h^* C\cap\ker h^*\bigr)\subseteq\PP(h^*FT^\ast X)
\]
under the projection $\PP(h^*FT^\ast X)\to W_{\mathbb F_p}$.

Let $\mathcal F$ be a constructible complex on $X$. The test $h\colon W\to X$ is \emph{\(\F\)-transversal} on an open subset of \(W\)
if the canonical morphism
\begin{equation}\label{eq:comparison}
 c_{\F,h}:h^*\F\otimes\R h^!\Lambda\longrightarrow\R h^!\F
\end{equation}
is an isomorphism there. It is adjoint to
\[
 \R h_!(h^*\F\otimes\R h^!\Lambda)
 \iso\F\otimes\R h_!\R h^!\Lambda\longrightarrow\F.
\]

\begin{definition}[{\cite[Definition 3.1.1]{SS}}]
Let $\mathcal F$ be a constructible complex on $X$, and let $C$ be a closed conical subset of $FT^\ast X$. We say that \(\F\) is \emph{microsupported on} \(C\) if \(C\) contains
the zero section over \(X_{\mathbb F_p}\cap\Supp\F\) and every \(C\)-transversal
test \(h:W\to X\) is \(\F\)-transversal on a neighbourhood of \(W_{\mathbb F_p}\)
in \(W\). Here \(\Supp\F\) denotes the closed support of \(\F\).
\end{definition}

\subsection{The complement of a closed immersion}\label{sub:complement}

In the remainder of this section, unless otherwise stated,
all schemes are assumed to be regular noetherian
\(\mathbb{Z}_{(p)}\)-schemes satisfying~(F).

Let \(s\colon M\to X\) be a smooth separated morphism of finite
type and let \(b\colon W\to M\) be a test. Then
\begin{equation}\label{eq:composition}
 sb\text{ is }\F\text{-transversal}
 \quad\Longleftrightarrow\quad
 b\text{ is }s^*\F\text{-transversal}.
\end{equation}
Indeed, working locally on \(M\), we may assume that \(s\)
is of constant relative dimension \(d\).
Under the canonical isomorphism
\(\R s^!(-)\simeq s^*(-)(d)[2d]\),
the morphism \(c_{\F,sb}\) is identified with
\(c_{s^*\F,b}(d)[2d]\)
\cite[Lemma~1.1.6 and Proposition~1.1.8(1)]{SS}.

For a morphism \(f\colon Y\to M\) and
\(\G\in D^b_c(M,\Lambda)\), write
\[
 \alpha_f(\G)\colon
 \G\otimes\R f_*\Lambda\longrightarrow\R f_*f^*\G
\]
for the canonical morphism.

We recall the following criterion for transversality
of a closed immersion \cite[Lemma~1.1.7(2)]{SS}. For a closed immersion \(i\colon W\hookrightarrow M\)
with complement \(u\colon U\hookrightarrow M\),
the localization triangles and the projection formula
give a morphism of distinguished triangles
\[
 \xymatrix@C=2em@R=2.2em{
 i_*(i^*\G\otimes\R i^!\Lambda)
 \ar[r]\ar[d]_{i_*c_{\G,i}}&
 \G\ar[r]\ar@{=}[d]&
 \G\otimes\R u_*\Lambda
 \ar[r]^-{+1}\ar[d]^{\alpha_u(\G)}&{}\\
 i_*\R i^!\G\ar[r]&
 \G\ar[r]&
 \R u_*u^*\G\ar[r]^-{+1}&{}
 }
\]
Thus we have
\begin{equation}\label{eq:complement}
 i\text{ is }\G\text{-transversal}
 \quad\Longleftrightarrow\quad
 \alpha_u(\G)\text{ is an isomorphism}. 
\end{equation}

\begin{lemma}\label{lem:complement}
Consider a commutative diagram
\[
 \xymatrix@C=3em@R=1.5em{
 H\ar@{^{(}->}[r]^e&
 P\ar[d]^\varphi&
 V\ar@{_{(}->}[l]_j\ar[d]^a\\
 W\ar@{^{(}->}[r]^i&
 M&
 U\ar@{_{(}->}[l]_u
 }
\]
where \(\varphi\) is proper and \(i\) and \(e\) are closed
immersions with complements \(u\) and \(j\), respectively.
Assume that \(a\colon V\to U\) is an affine space bundle.

Let \(\G\in D^b_c(M,\Lambda)\).
If \(e\) is \(\varphi^*\G\)-transversal on a neighbourhood
of \(H_{\mathbb F_p}\), then \(i\) is \(\G\)-transversal
on a neighbourhood of \(W_{\mathbb F_p}\).
\end{lemma}

\begin{proof}
Let \(N\) be an open neighbourhood of \(H_{\mathbb F_p}\)
on which \(e\) is \(\varphi^*\G\)-transversal.
Since \(\varphi e(H\setminus N)\) is closed in \(M\)
and disjoint from \(M_{\mathbb F_p}\), we may remove it
from \(M\) and assume that \(e\) is
\(\varphi^*\G\)-transversal.

Put \(q=\varphi j=ua\).
The morphism \(\alpha_q(\G)\) factors as
\[
 \begin{aligned}
 \G\otimes\R\varphi_*\R j_*\Lambda
 &\iso\R\varphi_*(\varphi^*\G\otimes\R j_*\Lambda)\\
 &\xrightarrow{\R\varphi_*\alpha_j(\varphi^*\G)}
       \R q_*q^*\G .
 \end{aligned}
\]
The first arrow is an isomorphism by the proper projection
formula, and the second by the \(\varphi^*\G\)-transversality
of \(e\) and \eqref{eq:complement}.

On the other hand, by \(\mathbf A^1\)-invariance
\cite[Exp.~XV, Cor.~2.2]{SGA}, the unit morphism
\[
 K\longrightarrow\R a_*a^*K
\]
is an isomorphism for every \(K\in D^b_c(U,\Lambda)\).
Applying this to \(\Lambda\) and \(u^*\G\), we obtain
the vertical isomorphisms in the commutative diagram
\[
 \xymatrix@C=4em@R=1.9em{
 \G\otimes\R u_*\Lambda
 \ar[r]^-{\alpha_u(\G)}\ar[d]_-{\sim}&
 \R u_*u^*\G\ar[d]^-{\sim}\\
 \G\otimes\R q_*\Lambda
 \ar[r]^-{\alpha_q(\G)}&
 \R q_*q^*\G .
 }
\]
Hence \(\alpha_u(\G)\) is an isomorphism, and the assertion
follows from \eqref{eq:complement}.
\end{proof}

\subsection{Reduction to hypersurfaces}

Let \(\F\in D^b_c(X,\Lambda)\).
We consider pairs \((h\colon W\to X,w)\) satisfying
\begin{equation*}\tag{*}\label{eq:test-pair}
  \left\{
  \begin{aligned}
    &h\text{ is of finite type},\\
    &w\in W_{\mathbb F_p}\text{ is a closed point and }
    \dim K_h(w)\leq 1.
  \end{aligned}
  \right.
\end{equation*}

We now introduce an important class of examples of $(h,w)$ 
satisfying \eqref{eq:test-pair}.

\begin{definition}
A \emph{hypersurface test} is a composite
\[
 \xymatrix@C=2.4em{
 h\colon W=V(f)\ar@{^{(}->}[r]^-i& M\ar[r]^-s&X,
 }
 \qquad M\subseteq\A_X^b\ \text{open},
\]
where \(W\) is a regular effective Cartier divisor on \(M\)
and the second morphism is the projection.
\end{definition}

\begin{lemma}\label{lem:hypersurface-test}
If \(h\colon W\to X\) is a hypersurface test, then
\((h,w)\) satisfies \eqref{eq:test-pair} for every closed
point \(w\) of \(W_{\mathbb F_p}\).
\end{lemma}

\begin{proof}
Write \(h=si\) as in the above definition and consider
the induced maps on FW-cotangent spaces
\[
 \xymatrix@C=3em{
 FT^\ast_{h(w)}X \ar[r]^{s^\ast}&
 FT^\ast_w M \ar[r]^{i^\ast}&
 FT^\ast_w W.
 }
\]
Since \(s\) is smooth, \(s^\ast\) is injective
\cite[Proposition~2.1.4]{SS}.
On the other hand, since \(i\) is a closed immersion of
codimension one, we have
\[
 \ker i^\ast=\langle\omega(f)(w)\rangle
\]
by \cite[Corollary~3.5]{FW}.
Hence
\[
 K_h(w)\simeq
 \operatorname{im}s^\ast\cap\ker i^\ast,
\]
which is of dimension at most one.
\end{proof}

The following lemma is the key ingredient in the proof of
Theorem~\ref{thm:existence}.

\begin{lemma}\label{lem:criterion}
Let \(C\subseteq FT^\ast X\) be a closed conical subset
containing the zero section over
\(X_{\mathbb F_p}\cap\Supp\F\).
Then the following conditions are equivalent.
\begin{enumerate}
\item
\(\F\) is microsupported on \(C\).

\item
For every pair \((h,w)\) satisfying \eqref{eq:test-pair},
if \(h\) is \(C\)-transversal at \(w\), then \(h\) is
\(\F\)-transversal on a neighbourhood of \(w\).

\item
Condition~\textup{(2)} holds for every pair \((h,w)\)
with \(h\) a hypersurface test.
\end{enumerate}
\end{lemma}
\begin{proof}
The implication \((1)\Rightarrow(2)\) follows from the
openness of \(C\)-transversality, and
\((2)\Rightarrow(3)\) is clear.

We prove \((3)\Rightarrow(1)\).
First, every \(C\)-transversal hypersurface test
\(h\colon W\to X\) is \(\F\)-transversal on a neighbourhood
of \(W_{\mathbb F_p}\).
Indeed, by (3), this holds on a neighbourhood of every
closed point of \(W_{\mathbb F_p}\), and these neighbourhoods
cover \(W_{\mathbb F_p}\) by condition~(F).

Let \(h\colon W\to X\) be an arbitrary \(C\)-transversal test.
We show that \(h\) is \(\F\)-transversal on a neighbourhood
of \(W_{\mathbb F_p}\).
Locally on \(W\), we may factor \(h\) as
\[
 \xymatrix@C=2.4em{
 W\ar@{^{(}->}[r]^i&M\ar[r]^s&X,
 }
 \qquad M\subseteq\A_X^b\ \text{open},
\]
where \(i\) is a closed immersion and \(s\) is the projection.
Since \(W\) and \(M\) are regular, after shrinking \(M\),
we may assume that
\[
 W=V(f_1,\ldots,f_r)
\]
for a regular sequence \(f_1,\ldots,f_r\) on \(M\).
The case \(r=0\) follows from smoothness, and the case
\(r=1\) has already been treated.
Assume \(r\geq 2\) and put
\[
 \varphi\colon P=\PP_M^{r-1}\longrightarrow M,\qquad
 H=V\Bigl(\sum_{\nu=1}^r T_\nu f_\nu\Bigr)\subseteq P.
\]
We have a commutative diagram
\[
 \xymatrix@C=2.8em@R=1.8em{
 Z=P\times_M W
 \ar@{^{(}->}[r]^-\iota\ar[d]_t&
 H\ar@{^{(}->}[r]^-e&
 P\ar[d]^-\varphi\\
 W\ar@{^{(}->}[rr]^-i&&M\ar[r]^-s&X.
 }
\]

We first show that \(H\) is regular.
Since \(H\setminus Z\) is a projective space bundle
of relative dimension \(r-2\) over \(M\setminus W\),
it suffices to consider a point \(y\in Z\).
Let \(\m_y\) be the maximal ideal of \(\OO_{P,y}\).
Since \(Z\) and \(P\) are regular and \(Z\) is of
codimension \(r\) in \(P\), the classes of
\(f_1,\ldots,f_r\) in \(\m_y/\m_y^2\) are linearly
independent.
Thus, choosing \(j\) such that \(T_j(y)\ne 0\), we have
\[
 f_j+\sum_{\nu\ne j}\frac{T_\nu}{T_j}f_\nu
 \notin\m_y^2.
\]
Hence \(H\) is regular at \(y\).

We next show that \(g:=s\varphi e\) is \(C\)-transversal.
Since \(g\) is smooth away from \(Z\), it suffices to
consider a geometric point \(y\) of \(Z_{\mathbb F_p}\).
By the smoothness of \(t\), we have
\[
 K_g(y)
 \subseteq K_{g\iota}(y)
 =K_{ht}(y)
 =K_h(t(y)).
\]
The assertion follows from the \(C\)-transversality of \(h\).

Since each standard affine chart of \(P\) is isomorphic
to \(\A_M^{r-1}\), which is open in \(\A_X^{b+r-1}\),
the restriction of \(g\) to each such chart is a
hypersurface test.
Hence \(g\) is \(\F\)-transversal on a neighbourhood
of \(H_{\mathbb F_p}\).
By \eqref{eq:composition}, it follows that \(e\) is
\(\varphi^*s^*\F\)-transversal on a neighbourhood
of \(H_{\mathbb F_p}\).

Finally, consider the commutative diagram
\[
 \xymatrix@C=3em@R=1.5em{
 H\ar@{^{(}->}[r]^e&
 P\ar[d]^\varphi&
 P\setminus H\ar@{_{(}->}[l]\ar[d]\\
 W\ar@{^{(}->}[r]^i&
 M&
 M\setminus W.\ar@{_{(}->}[l]
 }
\]We have an isomorphism
\[
 \begin{aligned}
 P\setminus H
 &\iso
 \Bigl\{\sum_{\nu=1}^r t_\nu f_\nu=1\Bigr\}
 \subseteq\A^r_{M\setminus W},\\
 [T_1:\cdots:T_r]
 &\longmapsto
 \left(\frac{T_i}{\sum_{\nu=1}^r T_\nu f_\nu}\right)_{1\leq i\leq r}.
 \end{aligned}
\]
Thus the right vertical morphism is an affine space bundle. Applying Lemma~\ref{lem:complement} to \(s^*\F\),
we conclude that \(i\) is \(s^*\F\)-transversal on a neighbourhood of \(W_{\mathbb F_p}\).
The assertion now follows from \eqref{eq:composition}.
\end{proof}
\begin{proof}[Proof of Theorem~\ref{thm:existence}]
Let \((C_\alpha)_\alpha\) be the family of all closed conical
subsets of \(FT^\ast X\) on which \(\F\) is microsupported.
This family is nonempty by \cite[Lemma~1.4.2(1)]{Relative}.
Put
\[
 C=\bigcap_\alpha C_\alpha.
\]
Clearly, \(C\) contains the zero section over
\(X_{\mathbb F_p}\cap\Supp\F\).
By Lemma~\ref{lem:criterion}, it suffices to verify
condition~(2) for \(C\).

Let \((h,w)\) be a pair satisfying \eqref{eq:test-pair}.
Since \(\dim K_h(w)\leq 1\) and each \(C_\alpha\) is conical,
we have
\[
 K_h(w)\cap C_{h(w)}\subseteq\{0\}
 \quad\Longleftrightarrow\quad
 K_h(w)\cap(C_\alpha)_{h(w)}\subseteq\{0\}
 \quad\text{for some }\alpha.
\]
Thus, if \(h\) is \(C\)-transversal at \(w\), then
\(h\) is \(C_\alpha\)-transversal on a neighbourhood of \(w\)
for some \(\alpha\), by the openness of \(C_\alpha\)-transversality.
Hence \(h\) is \(\F\)-transversal on a neighbourhood of \(w\),
as desired.
\end{proof}

\medskip

For later use, we give a description of \(\SSupp_X(\F)\)
in terms of pairs satisfying \eqref{eq:test-pair}.

\begin{definition}
For a test \(h\colon W\to X\), put
\[
 \operatorname{Bad}_{\F}(h):=
 W_{\mathbb F_p}\cap
 \overline{\{v\in W\mid (c_{\F,h})_{\bar v}
 \text{ is not an isomorphism}\}}^{\,W}.
\]
\end{definition}

Thus \(w\in\operatorname{Bad}_{\F}(h)\) if and only if
there is no open neighbourhood of \(w\) on which \(h\)
is \(\F\)-transversal.
For a non-separated morphism \(h\) of finite type,
we define \(\operatorname{Bad}_{\F}(h)\) locally on the source.

\begin{corollary}\label{cor:tests}
We have
\begin{equation}\label{eq:tests}
 \SSupp_X(\F)
 =0_{X_{\mathbb F_p}\cap\Supp\F}\ \cup\
 \overline{\bigcup_{(h,w)}K_h(w)},
\end{equation}
where the union runs over all pairs \((h,w)\) satisfying
\eqref{eq:test-pair} with \(w\in\operatorname{Bad}_{\F}(h)\). Moreover, the equality still holds if we restrict the union to hypersurface tests.
\end{corollary}

\begin{proof}
Let \((h,w)\) be a pair appearing in \eqref{eq:tests}.
For every closed conical subset \(C\subseteq FT^\ast X\)
on which \(\F\) is microsupported, we have
\[
 K_h(w)\cap C_{h(w)}\not\subseteq\{0\}
\]
by Lemma~\ref{lem:criterion}(2).
Since \(\dim K_h(w)\leq 1\) and \(C\) is conical,
it follows that \(K_h(w)\) is a line contained in \(C_{h(w)}\).
This proves the inclusion from right to left.

Conversely, let \(C\) be the right-hand side of
\eqref{eq:tests} with the union restricted to hypersurface
tests.
By construction, \(C\) satisfies condition~(3) of
Lemma~\ref{lem:criterion}.
Hence \(\F\) is microsupported on \(C\), proving the assertion.
\end{proof}

\begin{corollary}\label{cor:etale}
Let \(u\colon U\to X\) be an \'etale morphism of finite type.
Under the canonical identification
\(FT^\ast U\simeq u^*FT^\ast X\), we have
\[
 \SSupp_U(u^*\F)=u^*\SSupp_X(\F).
\]
\end{corollary}

\begin{proof}
The inclusion from left to right follows by composing
tests with \(u\) and applying \eqref{eq:composition}.

For the reverse inclusion, let \(h\colon W\to X\) be
a hypersurface test and consider the cartesian diagram
\[
 \xymatrix@C=3em@R=1.8em{
 W_U\ar[r]^v\ar[d]_{h_U}&W\ar[d]^h\\
 U\ar[r]^u&X.
 }
\]
Then \(h_U\) is also a hypersurface test.
By \'etale base change, we have
\[
 c_{u^*\F,h_U}\simeq v^*c_{\F,h}.
\]
Since inverse image under an open map commutes with closure,
it follows that
\[
 \operatorname{Bad}_{u^*\F}(h_U)
 =v^{-1}\operatorname{Bad}_{\F}(h).
\]
Moreover, for every geometric point \(w'\) of
\(W_{U,\mathbb F_p}\), we have
\[
 K_{h_U}(w')=K_h(v(w'))
\]
under the canonical identification of FW-cotangent spaces.

Since every point of \(W_U\) lying over a closed point
of \(W\) is closed and the morphism
\(FT^\ast U\to FT^\ast X\) is open, the reverse inclusion
follows from Corollary~\ref{cor:tests}.
\end{proof}

\section{Proof of Theorem~\ref{thm:dimension} assuming Theorem~\ref{thm:generic}}\label{sec:bound}

In this section and the next, let \(S=\Spec R\) be as in
Theorem~\ref{thm:dimension} and fix a uniformizer \(\pi\) of \(R\).
For a regular scheme \(X\) of finite type over \(S\), we write
\[
 E_X:=FT^\ast X|_{X_s},\qquad
 E_{X,x}:=FT^\ast_x X
 \quad (x\to X_s\text{ a geometric point}).
\]
Since \((X_{\mathbb F_p})_{\red}=(X_s)_{\red}\), we regard
\(\SSupp_X(\F)\) as a closed conical subset of \(E_X\).
We also write \(\pSS_X(\F):=\PP(\SSupp_X(\F))\).

We first reduce the proof of Theorem~\ref{thm:dimension}
to the case \(X=P=\PP_S^m\).
Let \(i\colon P\hookrightarrow P'\) be the cubic Veronese
embedding and let \(\xi\) be the generic point of
\((P')^\vee_s\).
The key step is to show that
\[
 \dim\SSupp_P(\F)>m+1
 \quad\Longrightarrow\quad
 \dim\bigl(\pSS_{(P')^\vee}(\Rad(i_*\F))\bigr)_\xi>0,
\]
where \(\Rad\) denotes the Radon transform.
We then rule out the latter possibility using
Theorem~\ref{thm:generic}.

\subsection{Reduction to projective space}\label{sub:projective}

Let \(f\colon Y\to X\) be a morphism of regular schemes of
finite type over \(S\). Consider the correspondence
\[
 \xymatrix@C=3em{
 E_Y & Y_s\times_{X_s}E_X
 \ar[l]_{f^*}\ar[r]^-{\operatorname{pr}_2}
 & E_X .
 }
\]
If \(f\) is smooth, then \(f^*\) is a closed immersion.
For a closed conical subset \(C\subseteq E_X\), put
\[
 f^\circ C:=f^*(\operatorname{pr}_2^{-1}C)\subseteq E_Y.
\]
If \(f\) is proper, then so is \(\operatorname{pr}_2\).
For a closed conical subset \(D\subseteq E_Y\), put
\[
 f_\circ D:=\operatorname{pr}_2((f^*)^{-1}D)\subseteq E_X.
\]

By \cite[Proposition~3.1.3]{SS}, we have
\begin{equation}\label{eq:operations}
 \begin{aligned}
 \SSupp_Y(f^*\F)&\subseteq f^\circ\SSupp_X(\F)
   &&\text{if \(f\) is smooth and separated},\\
 \SSupp_X(\R f_*\G)&\subseteq f_\circ\SSupp_Y(\G)
   &&\text{if \(f\) is proper}
 \end{aligned}
\end{equation}
for \(\F\in D^b_c(X,\Lambda)\) and
\(\G\in D^b_c(Y,\Lambda)\).

For a closed immersion, the second inclusion in
\eqref{eq:operations} is an equality.

\begin{lemma}\label{lm:closed immersion}
Let \(i\colon X\hookrightarrow Y\) be a closed immersion
of regular schemes of finite type over \(S\).
For \(\F\in D^b_c(X,\Lambda)\), we have
\[
 \SSupp_Y(i_*\F)
 =i_\circ\SSupp_X(\F)
 =(i^*)^{-1}\SSupp_X(\F),
\]
where \(i^*\colon E_Y|_{X_s}\to E_X\) is the canonical
morphism of vector bundles.

The assignment
\[
 C\longmapsto(i^*)^{-1}C
\]
induces a bijection between the irreducible components
of \(\SSupp_X(\F)\) and those of \(\SSupp_Y(i_*\F)\).
Moreover, if \(i\) has constant codimension \(c\), we have
\[
 \dim(i^*)^{-1}C=\dim C+c.
\]
\end{lemma}
\begin{proof}
The inclusion \(\subseteq\) follows from \eqref{eq:operations}.
We prove the reverse inclusion.

Let \(\mathcal I_X\) denote the ideal sheaf of \(X\) in \(Y\).
By \cite[Corollary~3.5]{FW}, the morphism
\[
 i^*\colon E_Y|_{X_s}\longrightarrow E_X
\]
is surjective and, for every closed point \(x\in X_s\),
we have
\begin{equation}\label{eq:kernel}
 \ker(i^*\colon E_{Y,i(x)}\to E_{X,x})
 =\{\omega(g)(i(x))\mid g\in\mathcal I_{X,i(x)}\}.
\end{equation}
Here we use the perfectness of \(k\).

Since \(i^*\) is open, inverse image commutes with closure.
Thus, by Corollary~\ref{cor:tests}, it suffices to consider
the following two cases.

\smallskip
\noindent\emph{Lifting a hypersurface test.}
Let \(h\colon W\to X\) be a hypersurface test and let
\(w\in\operatorname{Bad}_{\F}(h)\) be a closed point.
Put \(x=h(w)\).
Locally at \(w\), consider a cartesian diagram
\[
 \xymatrix@C=3em@R=2em{
 W=V(f)\ar@{^{(}->}[r]^-e
 \ar@/^1.5pc/[rr]^h\ar@{^{(}->}[d]_{i_W}
 &M\ar[r]^s\ar@{^{(}->}[d]_{i_M}
 &X\ar@{^{(}->}[d]^i\\
 W_Y=V(\widetilde f)\ar@{^{(}->}[r]_-{e_Y}
 \ar@/_1.5pc/[rr]_{h_Y}
 &M_Y\ar[r]_{s_Y}&Y,
 }
\]
where \(M_Y\subseteq\A_Y^b\) is open and
\(\widetilde f\) is any lift of \(f\).
Since \(W\) is a regular effective Cartier divisor on \(M\),
we have
\[
 f\notin\m_{M,w}^2
 \quad\Longrightarrow\quad
 \widetilde f\notin\m_{M_Y,w}^2.
\]
Thus, after shrinking around \(w\), \(h_Y\) is a
hypersurface test.

Since \(f\) is a nonzerodivisor on \(M\), the outer square
is Tor-independent. Hence, by
\cite[Lemmas~1.1.2(3) and~1.1.4]{SS}, we have a commutative
diagram
\[
 \xymatrix@C=3em@R=2em{
 h_Y^*i_*\F\otimes\R h_Y^!\Lambda
 \ar[r]^-{c_{i_*\F,h_Y}}\ar[d]_-{\sim}
 &\R h_Y^!i_*\F\ar[d]^-{\sim}\\
 i_{W*}(h^*\F\otimes\R h^!\Lambda)
 \ar[r]_-{i_{W*}c_{\F,h}}
 &i_{W*}\R h^!\F .
 }
\]
It follows that
\(w\in\operatorname{Bad}_{i_*\F}(h_Y)\)
for every such lift \(h_Y\).
In particular, by Corollary~\ref{cor:tests},
\[
 K_{h_Y}(w)\subseteq\SSupp_Y(i_*\F)_{i(x)}.
\]

We now vary the lift \(\widetilde f\).
Since \(K_h(w)\) is a line, we may write
\[
 K_h(w)=\langle\nu\rangle,\qquad
 s^*\nu=\omega(f)(w).
\]
Let \(\widetilde\nu\in E_{Y,i(x)}\) be any lift of \(\nu\).
Since
\[
 s_Y^*\widetilde\nu-\omega(\widetilde f)(w)
 \in\ker i_M^*,
\]
applying \eqref{eq:kernel} to \(i_M\), we obtain a local
section \(g\) of the ideal sheaf of \(M\) in \(M_Y\) such that
\[
 s_Y^*\widetilde\nu-\omega(\widetilde f)(w)=\omega(g)(w).
\]
Replacing \(\widetilde f\) by \(\widetilde f+g\), we may
therefore assume that
\[
 \omega(\widetilde f)(w)=s_Y^*\widetilde\nu
\]
by \eqref{eq:fw-rules}.
Thus
\[
 \langle\widetilde\nu\rangle
 =K_{h_Y}(w)\subseteq\SSupp_Y(i_*\F)_{i(x)}.
\]
Since \(\widetilde\nu\) was arbitrary, taking the closure gives
\[
 (i^*)^{-1}(K_h(w))\subseteq\SSupp_Y(i_*\F)_{i(x)}.
\]

\smallskip
\noindent\emph{Lifting the zero section.}
Let \(x\in X_s\cap\Supp\F\) be a closed point and let
\(0\ne\widetilde\nu\in\ker i^*\) at \(x\).
By \eqref{eq:kernel}, there exists
\(g\in\mathcal I_{X,i(x)}\) such that
\[
 \omega(g)(i(x))=\widetilde\nu.
\]
Since \(g\notin\m_{Y,i(x)}^2\), after shrinking \(Y\)
around \(i(x)\), we obtain a factorization
\[
 \xymatrix@C=2.5em{
 X\ar@{^{(}->}[r]^-a&H=V(g)\ar@{^{(}->}[r]^-e&Y,
 }
\]
where \(H\) is a regular effective Cartier divisor on \(Y\).

By absolute purity, the comparison morphism is
\[
 c_{i_*\F,e}\colon a_*\F(-1)[-2]\longrightarrow a_*\F.
\]
Since \(x\in\Supp\F\) and \(\F\) is bounded, this cannot
be an isomorphism on any neighbourhood of \(i(x)\).
Hence
\[
 \langle\widetilde\nu\rangle
 =K_e(i(x))\subseteq\SSupp_Y(i_*\F)_{i(x)}.
\]
The zero vector itself belongs to \(\SSupp_Y(i_*\F)_{i(x)}\)
by the support condition.

This proves the reverse inclusion.
The remaining assertions follow from the fact that
\(i^*\) is locally a projection with affine space fibres
of dimension equal to the codimension of \(i\).
\end{proof}

Let \(C\) be an irreducible component of \(\SSupp_X(\F)\).
To prove Theorem~\ref{thm:dimension}, we may, by
Corollary~\ref{cor:etale}, replace \(X\) by an affine open
subscheme meeting the image of \(C\).
Choose a sequence of immersions
\[
 \xymatrix@C=2.5em{
 X\ar@{^{(}->}[r]^i&\A_S^m\ar@{^{(}->}[r]^j&\PP_S^m,
 }
 \qquad i\ \text{closed},\quad j\ \text{open},\quad m\geq1.
\]
Near \(X_s\), the codimension of \(i\) is \(m+1-n\).
By Lemma~\ref{lm:closed immersion} and
Corollary~\ref{cor:etale}, the closure of \((i^*)^{-1}C\)
in \(E_{\PP_S^m}\) is an irreducible component of
\(\SSupp_{\PP_S^m}(j_!i_*\F)\) of dimension
\[
 \dim C+m+1-n.
\]
Thus, to prove that \(\dim C\leq n\), it suffices to
consider the case \(X=\PP_S^m\).

\subsection{The incidence correspondence}\label{sub:incidence}

Let \(Y\) be a smooth scheme of finite type over \(S\). We have a canonical short exact sequence
\begin{equation}\label{eq:FW}
 0\longrightarrow L_Y\longrightarrow E_Y
 \xrightarrow{\rho_Y} F_{Y_s}^*T^\ast Y_s\longrightarrow 0
\end{equation}
by \cite[Corollary~3.5]{FW}. In \'etale coordinates \(x_1,\ldots,x_d\) on \(Y\) over \(S\),
the sections \(\omega(\pi),\omega(x_1),\ldots,\omega(x_d)\)
form a basis of \(E_Y\).

We call a direction in \(\PP(L_Y)\) \emph{vertical}.
For a closed conical subset \(C\subseteq E_Y\), we write
\[
 \PP(C)_{\nv}:=\PP(C)\setminus\PP(L_Y).
\]
The projection away from \(\PP(L_Y)\) defines an affine
line bundle
\[
 r_Y\colon \PP(E_Y)_{\nv}
 \longrightarrow\PP(F_{Y_s}^*T^\ast Y_s),
 \qquad [\nu]\longmapsto[\rho_Y(\nu)].
\]

Let \(P=\PP_S^m\) and let \(P^\vee\) be its dual projective
space. Consider the incidence correspondence
\[
 \xymatrix@C=2.5em{
 P & Q\ar[l]_{q_1}\ar[r]^{q_2} & P^\vee,
 }
 \qquad Q=\{(x,H)\in P\times_S P^\vee\mid x\in H\}.
\]
Since \(q_1\) and \(q_2\) are smooth, the induced morphisms
of cotangent bundles and FW-cotangent bundles are injective.
Identifying the pullbacks with their images, we put
\[
 \begin{aligned}
 \mathcal T
 &:=q_{1,s}^*T^\ast P_s\cap q_{2,s}^*T^\ast P_s^\vee
 &&\subseteq T^\ast Q_s,\\
 \mathcal A
 &:=q_{1,s}^*E_P\cap q_{2,s}^*E_{P^\vee}
 &&\subseteq E_Q.
 \end{aligned}
\]

\begin{lemma}\label{lem:A}
The intersections \(\mathcal T\) and \(\mathcal A\) are
subbundles of ranks one and two, respectively.
Moreover, we have an exact sequence
\[
 0\longrightarrow L_Q\longrightarrow\mathcal A
 \xrightarrow{\rho_Q}F_{Q_s}^*\mathcal T\longrightarrow 0.
\]
\end{lemma}

\begin{proof}
Since \(Q_s\hookrightarrow P_s\times_k P_s^\vee\) is
a closed immersion, we have an exact sequence
\[
 0\longrightarrow\mathcal T
 \xrightarrow{\Delta}
 q_{1,s}^*T^\ast P_s\oplus q_{2,s}^*T^\ast P_s^\vee
 \xrightarrow{(u,v)\mapsto u-v}
 T^\ast Q_s\longrightarrow 0.
\]
Thus \(\mathcal T\) is a line subbundle.
Pulling back this sequence by \(F_{Q_s}\), we obtain
\[
 F_{Q_s}^*\mathcal T
 =F_{Q_s}^*q_{1,s}^*T^\ast P_s
 \cap F_{Q_s}^*q_{2,s}^*T^\ast P_s^\vee.
\]
By the functoriality of \eqref{eq:FW}, we have
\[
 \mathcal A=\rho_Q^{-1}(F_{Q_s}^*\mathcal T).
\]
The assertion follows from \eqref{eq:FW}.
\end{proof}
The inclusions
\[
 \mathcal A\hookrightarrow q_{1,s}^*E_P,\qquad
 \mathcal A\hookrightarrow q_{2,s}^*E_{P^\vee}
\]
induce morphisms
\[
 \xymatrix@C=2.5em{
 \PP(E_P)_{\nv} &
 \PP(\mathcal A)_{\nv}\ar[l]_\alpha\ar[r]^\beta &
 \PP(E_{P^\vee})_{\nv}.
 }
\]
\begin{lemma}\label{lem:incidence}
Both \(\alpha\) and \(\beta\) are universal homeomorphisms.
\end{lemma}

\begin{proof}
The identification
\[
 Q_s\iso\PP(T^\ast P_s),\qquad
 (x,H)\longmapsto \bigl(x,\ker(T^\ast_xP_s\to T^\ast_xH)\bigr), 
\]
is induced by the line subbundle \(\mathcal T\subseteq q_{1,s}^*T^\ast P_s\). Thus the line \(F_{Q_s}^*\mathcal T\) is classified by
\[
 F_{Q_s/P_s}\colon Q_s\longrightarrow
 Q_s\times_{P_s,F_{P_s}}P_s=\PP(F_{P_s}^*T^\ast P_s).
\]
By Lemma~\ref{lem:A},
\(\mathcal A=(q_{1,s}^*\rho_P)^{-1}(F_{Q_s}^*\mathcal T)\)
inside \(q_{1,s}^*E_P\). Consequently the square
\begin{equation}\label{eq:incidence}
 \xymatrix@C=3.5em@R=2em{
 \PP(\mathcal A)_{\nv}\ar[r]^\alpha\ar[d]&
 \PP(E_P)_{\nv}\ar[d]^{r_P}\\
 Q_s\ar[r]^-{F_{Q_s/P_s}}&
 \PP(F_{P_s}^*T^\ast P_s)
 }
\end{equation}
is cartesian. Hence \(\alpha\) is a universal homeomorphism by
base change. Interchanging \(P\) and \(P^\vee\) proves the assertion
for \(\beta\).
\end{proof}

By the preceding lemma, we obtain a homeomorphism of
the underlying topological spaces
\begin{equation}\label{eq:lambda}
 \lambda_P:=\beta\circ\alpha^{-1}\colon
 \PP(E_P)_{\nv}\iso\PP(E_{P^\vee})_{\nv},
\end{equation}
which we call the \emph{Legendre transform}.
By symmetry, we have \(\lambda_{P^\vee}=\lambda_P^{-1}\).

For any algebraically closed extension \(\Omega\) of \(k\),
both \(\alpha\) and \(\beta\) induce bijections on
\(\Omega\)-valued points.
We use the same notation \(\lambda_P\) for the resulting bijection. For \((x,H)\in Q_s(\Omega)\) and
\([\nu]\in\PP(E_{P,x})_{\nv}(\Omega)\),
it follows from \eqref{eq:incidence} that
\begin{equation}\label{eq:lambda-base}
 \lambda_P([\nu])\in\PP(E_{P^\vee,H})_{\nv}(\Omega)
 \quad\Longleftrightarrow\quad
 r_P([\nu])=F_{Q_s/P_s}(x,H).
\end{equation}

\subsection{The Radon transform}\label{sub:radon}

We define the Radon transforms
\[
 \xymatrix@C=4em{
 D^b_c(P,\Lambda)\ar@/^1pc/[r]^{\Rad}
 &D^b_c(P^\vee,\Lambda)\ar@/^1pc/[l]^{\Rad^\vee}
 }
\]
by
\[
 \Rad\F:=\R(q_2)_*q_1^*\F,\qquad
 \Rad^\vee\G:=\R(q_1)_*q_2^*\G.
\]

\begin{lemma}\label{lm:radon}
For \(\F\in D^b_c(P,\Lambda)\), we have
\begin{equation}\label{eq:radon}
 \lambda_P\bigl(\pSS_P(\F)_{\nv}\bigr)
 =\pSS_{P^\vee}(\Rad\F)_{\nv}.
\end{equation}
\end{lemma}

\begin{proof}
Let \(C\subseteq E_P\) be a closed conical subset.
Since \(q_1^\circ C\subseteq q_{1,s}^*E_P\), we have
\[
 q_1^\circ C\cap q_{2,s}^*E_{P^\vee}
 =q_1^\circ C\cap\mathcal A
 \quad\text{in }E_Q.
\]
Hence, by the definitions of \(\alpha\) and \(\beta\),
\[
 \begin{aligned}
 \PP\bigl((q_2)_\circ q_1^\circ C\bigr)_{\nv}
 &=\beta\bigl(\PP(q_1^\circ C\cap\mathcal A)_{\nv}\bigr)\\
 &=\beta\bigl(\alpha^{-1}(\PP(C)_{\nv})\bigr)\\
 &=\lambda_P\bigl(\PP(C)_{\nv}\bigr).
 \end{aligned}
\]
Applying \eqref{eq:operations} to \(q_1\) and \(q_2\),
we obtain
\[
 \pSS_{P^\vee}(\Rad\F)_{\nv}
 \subseteq\lambda_P\bigl(\pSS_P(\F)_{\nv}\bigr).
\]

For the reverse inclusion, let \(a\colon P\to S\) be the
structure morphism.
By \cite[Proposition~2.4.9(2)]{Relative}, we have a
distinguished triangle
\[
 \bigoplus_{j=0}^{m-2}a^*\R a_*\F(-j)[-2j]
 \longrightarrow\Rad^\vee\Rad\F
 \longrightarrow\F(1-m)[2-2m]\xrightarrow{+1}.
\]
Since the first term is microsupported on
\(a^\circ E_S=L_P\) by \eqref{eq:operations},
we obtain
\[
 \pSS_P(\F)_{\nv}
 =\pSS_P(\Rad^\vee\Rad\F)_{\nv}.
\]
Applying the preceding inclusion to \(\Rad\F\), we get
\[
 \pSS_P(\F)_{\nv}
 \subseteq\lambda_{P^\vee}
 \bigl(\pSS_{P^\vee}(\Rad\F)_{\nv}\bigr).
\]
The assertion follows from
\(\lambda_{P^\vee}=\lambda_P^{-1}\).
\end{proof}
\subsection{The cubic Veronese embedding}\label{sub:cubic}

Let $P=\PP^m_S$ and let \(\F\in D^b_c(P,\Lambda)\). Suppose, towards a contradiction,
that \(\SSupp_P(\F)\) has an irreducible component \(C\) with
\(d_C:=\dim C>m+1\). Since \(\dim L_P=m+1\), the open subset
\(\PP(C)_{\nv}\) of \(\PP(C)\) is nonempty, of dimension \(d_C-1\).
We first pass from FW cotangent bundles to ordinary cotangent
bundles using \eqref{eq:incidence}. Put
\[
 D:=F_{Q_s/P_s}^{-1}\bigl(r_P(\PP(C)_{\nv})\bigr)
       \subseteq Q_s=\PP(T^\ast P_s).
\]
Thus, at a geometric point \(x\) with algebraically closed residue field,
\[
 (x,\delta)\in D
 \quad\Longleftrightarrow\quad
 \delta^{(p)}=\langle\rho_P(\nu)\rangle
 \quad\text{for some }\nu\in C_x\setminus L_{P,x}.
\]
Here \(\delta^{(p)}\) denotes the Frobenius pullback of the line
\(\delta\).
Since \(r_P\) is an  affine line bundle and \(F_{Q_s/P_s}\) is a
universal homeomorphism, \(D\) is irreducible and constructible, with
\begin{equation}\label{eq:b}
 d_D:=\dim\overline D\geq d_C-2\geq m, 
\end{equation}
where $\overline D$ denotes the closure of $D$ in $Q_s$.

Consider the cubic Veronese embedding
\[
 i\colon P\hookrightarrow P'=\PP^{N_3}_S,\qquad
 N_3+1=\binom{m+3}{3}.
\]
By Lemma~\ref{lm:closed immersion}, the inverse image of \(C\) under
\[
 i^\ast\colon E_{P'}\times_{P'_s}P_s\longrightarrow E_P
\]
is an irreducible component of \(\SSupp_{P'}(i_*\F)\). Put
\[
 U:=\PP\bigl((i^\ast)^{-1}(C)\bigr)
       \setminus\PP\bigl((i^\ast)^{-1}(L_P)\bigr).
\]
Since \(i^\ast\) maps \(L_{P'}|_{P_s}\) isomorphically onto \(L_P\),
we have \(U\subseteq\PP(E_{P'})_{\nv}\). The projection
\[
 U\longrightarrow\PP(C)_{\nv},\qquad
 [\widetilde\nu]\longmapsto[i^\ast\widetilde\nu]
\]
is an affine space bundle of relative dimension \(N_3-m\).
In particular, \(U\) is irreducible and
\begin{equation}\label{eq:U}
 \dim U=d_C-1+N_3-m>N_3.
\end{equation}
Applying \eqref{eq:radon} to \(P'\), we obtain
\[
 \lambda_{P'}(U)\subseteq
 \pSS_{(P')^\vee}\bigl(\Rad(i_*\F)\bigr)_{\nv}.
\]
We show that \(\lambda_{P'}(U)\) meets the generic fibre over
\((P')^\vee_s\) by adapting the two-point argument of
\cite[\S4.3]{Beilinson}.

\begin{lemma}\label{lem:dom}
If \(d_D\geq m\), then \(\lambda_{P'}(U)\) dominates \((P')^\vee_s\).
\end{lemma}
\begin{proof}
Choose a dense open subset \(D^\circ\) of \(\overline D\)
contained in \(D\), and give it the reduced structure.
For a hyperplane \(\widetilde H\subset P'_s\) defined by
a linear form \(\widetilde\varphi\), put
\[
 \varphi:=i_s^\ast\widetilde\varphi
 \in H^0(P_s,\OO_{P_s}(3)).
\]
Thus \(i_s^{-1}(\widetilde H)=V(\varphi)\).
Consider the locally closed subscheme
\[
 I=\bigl\{((x,\delta),\widetilde H)\in
 D^\circ\times(P')^\vee_s
 \mid \varphi(x)=0,\ d\varphi_x\in\delta\setminus\{0\}\bigr\}.
\]
Since \(\varphi(x)=0\), the condition on \(d\varphi_x\)
is independent of the choice of a local trivialization
of \(\OO_{P_s}(3)\).

Let
\[
 \operatorname{pr}\colon\PP(E_{(P')^\vee})
 \longrightarrow(P')^\vee_s,\qquad
 \operatorname{pr}_2\colon I\longrightarrow(P')^\vee_s
\]
be the projections. We first show that
\[
 \operatorname{pr}_2(I)
 \subseteq\operatorname{pr}\bigl(\lambda_{P'}(U)\bigr).
\]

Let \(((x,\delta),\widetilde H)\) be a geometric point
of \(I\) with algebraically closed residue field.
Choose a local trivialization of \(\OO_{P'_s}(1)\)
around \(i_s(x)\) and use the induced trivialization
of \(\OO_{P_s}(3)\) around \(x\).
Since \(\delta=\langle d\varphi_x\rangle\), by the
definition of \(D\) and the conicality of \(C\),
we may choose \(\nu\in C_x\) such that
\[
 \rho_P(\nu)=(d\varphi_x)^{(p)}.
\]
By the functoriality of \eqref{eq:FW}, we have a
commutative diagram with exact rows
\[
 \xymatrix@C=1.5em@R=2em{
  0\ar[r]
  &L_{P',i(x)}\ar[r]\ar[d]_-{\sim}^-{i^\ast}
  &E_{P',i(x)}\ar[r]^-{\rho_{P'}}\ar[d]^{i^\ast}
  &(F^\ast T^\ast P'_s)_{i(x)}
    \ar[r]\ar[d]^{F^\ast(di_s)^\vee}
  &0\\
  0\ar[r]
  &L_{P,x}\ar[r]
  &E_{P,x}\ar[r]^-{\rho_P}
  &(F^\ast T^\ast P_s)_x\ar[r]
  &0.
 }
\]
Since the left vertical arrow is an isomorphism,
the right square is cartesian.
As
\[
 F^\ast(di_s)^\vee
 \bigl((d\widetilde\varphi_{i(x)})^{(p)}\bigr)
 =(d\varphi_x)^{(p)}=\rho_P(\nu),
\]
there exists a unique \(\widetilde\nu\in E_{P',i(x)}\)
such that
\[
 i^\ast\widetilde\nu=\nu,\qquad
 \rho_{P'}(\widetilde\nu)
 =(d\widetilde\varphi_{i(x)})^{(p)}.
\]
The first equality implies that \([\widetilde\nu]\in U\),
while the second, together with \eqref{eq:lambda-base},
gives
\[
 \operatorname{pr}\bigl(\lambda_{P'}([\widetilde\nu])\bigr)
 =\widetilde H.
\]
This proves the desired inclusion.

It remains to show that \(\operatorname{pr}_2\)
is dominant.
For this, we estimate the dimension of
\[
 (I\times_{(P')^\vee_s}I)\setminus\Delta_I
\]
using the fact that cubics separate first jets
at any two distinct points.

Let \(x_0,x_1\in P_s(k)\) be two distinct points. Choose homogeneous coordinates in which
\[
 x_0=[1:0:\cdots:0],\qquad
 x_1=[0:1:\cdots:0].
\]
Trivializing \(\OO_{P_s}(3)\) by \(X_0^3\) and \(X_1^3\) around \(x_0\) and \(x_1\), respectively, we claim that the linear map
\begin{equation}\label{eq:two-points}
 \begin{aligned}
 H^0(P_s,\OO_{P_s}(3))
 &\longrightarrow
 \bigoplus_{a=0}^1\bigl(k\oplus T_{x_a}^\ast P_s\bigr),\\
 \varphi&\longmapsto
 \bigl(\varphi(x_a),d\varphi_{x_a}\bigr)_{a=0,1}
 \end{aligned}
\end{equation}
is surjective. Indeed, we have
\[
 \renewcommand{\arraystretch}{1.3}
 \begin{array}{c|cc}
   & \text{first jet at }x_0 & \text{first jet at }x_1\\
   \hline
   X_0^2X_j & X_j/X_0 & 0\\
   X_1^2X_j & 0 & X_j/X_1
 \end{array}
 \qquad(0\leq j\leq m).
\]
The same argument applies over any algebraically closed extension of \(k\). 

In particular, for a fixed \((x,\delta)\in D^\circ\),
the conditions
\[
 \varphi(x)=0,\qquad d\varphi_x\in\delta
\]
impose \(m\) independent linear conditions on \(\varphi\),
and the additional condition \(d\varphi_x=0\) imposes
one further independent linear condition.
Thus \(I\) is the complement of a relative hyperplane
in a \(\PP^{N_3-m}\)-bundle over \(D^\circ\).
In particular, \(I\) is irreducible and
\[
 \dim I=d_D+N_3-m\geq N_3.
\]

For a fixed \(\widetilde H\), the line
\(\delta=\langle d\varphi_x\rangle\) is determined by \(x\).
Thus we have a projection
\[
 \xymatrix@C=1.8em@R=1.6em{
 (I\times_{(P')^\vee_s}I)\setminus\Delta_I\ar[d]
 &\bigl((x_0,\delta_0),(x_1,\delta_1),\widetilde H\bigr)
   \ar@{|->}[d]\\
 (D^\circ\times D^\circ)\setminus(D^\circ\times_{P_s}D^\circ)
 &\bigl((x_0,\delta_0),(x_1,\delta_1)\bigr).
 }
\]
By \eqref{eq:two-points}, the conditions
\[
 \varphi(x_a)=0,\qquad d\varphi_{x_a}\in\delta_a
 \qquad(a=0,1)
\]
impose \(2m\) independent linear conditions on \(\varphi\), and the additional conditions
\[
 d\varphi_{x_0}=0,\qquad d\varphi_{x_1}=0
\]
impose two further independent linear conditions. Hence each geometric fibre of the above projection
is the complement of two distinct hyperplanes in
\(\PP^{N_3-2m}\). 
Consequently,
\[
 \dim\bigl((I\times_{(P')^\vee_s}I)\setminus\Delta_I\bigr)
 \leq 2d_D+N_3-2m.
\]

By the dimension formula applied over the generic point
of \(\overline{\operatorname{pr}_2(I)}\), we obtain
\[
 \begin{aligned}
 2\dim I-\dim\overline{\operatorname{pr}_2(I)}
 &\leq\dim(I\times_{(P')^\vee_s}I)\\
 &\leq\max\bigl\{\dim I,\ 2d_D+N_3-2m\bigr\}\\
 &=2\dim I-N_3.
 \end{aligned}
\]
Thus \(\dim\overline{\operatorname{pr}_2(I)}\geq N_3\),
which proves the dominance of \(\operatorname{pr}_2\).
\end{proof}

\subsection{Conclusion of the proof}

\begin{lemma}\label{lem:generic-fibre}
Assume Theorem~\ref{thm:generic}.
Let \(X\) be a smooth scheme of finite type over \(S\),
let \(\G\in D^b_c(X,\Lambda)\), and let \(\xi\) be a
generic point of \(X_s\).
Then \(\pSS_X(\G)_\xi\) is finite over \(\kappa(\xi)\).
\end{lemma}

\begin{proof}
Let \(j\colon X_\eta\hookrightarrow X\) and
\(i\colon X_s\hookrightarrow X\) be the inclusions.
By Corollary~\ref{cor:etale}, we may shrink \(X\) around
\(\xi\) so that both \(j^\ast\G\) and \(i^\ast\G\)
have locally constant cohomology sheaves.
Indeed, since \(\OO_{X,\xi}\) is a discrete valuation ring,
the only generalization of \(\xi\) in \(X_\eta\) is
the generic point of the irreducible component of \(X\)
containing \(\xi\).

By \cite[Lemma~3.1.2(2)]{SS}, \(i^\ast\G\) is microsupported
on the zero section.
Hence Lemma~\ref{lm:closed immersion} gives
\[
 \SSupp_X(i_*i^\ast\G)\subseteq\ker i^\ast=L_X.
\]
By the localization triangle
\[
 \xymatrix@C=2em{
 j_!j^\ast\G\ar[r]&\G\ar[r]&i_*i^\ast\G\ar[r]^-{+1}&{}
 }
\]
and d\'evissage, we obtain
\[
 \begin{aligned}
 \SSupp_X(\G)
 &\subseteq L_X\cup\SSupp_X(j_!j^\ast\G)\\
 &\subseteq L_X\cup
 \bigcup_a\SSupp_X\bigl(j_!\mathcal H^a(j^\ast\G)\bigr).
 \end{aligned}
\]
By Theorem~\ref{thm:generic}, the geometric fibre of
the right-hand side at \(\xi\) is contained in a finite
union of lines.
The assertion follows by projectivizing.
\end{proof}

\begin{proof}[Proof of Theorem~\ref{thm:dimension}]
By \S\ref{sub:projective}, we may assume that
\(X=P=\PP_S^m\).
Suppose that \(\SSupp_P(\F)\) has an irreducible component
\(C\) of dimension \(d_C>m+1\).
We retain the notation of \S\ref{sub:cubic}.

Let \(\xi\) be the generic point of \((P')^\vee_s\).
By \eqref{eq:b} and Lemma~\ref{lem:dom}, the irreducible
closed subset
\[
 \overline{\lambda_{P'}(U)}
 \subseteq\pSS_{(P')^\vee}\bigl(\Rad(i_*\F)\bigr)
\]
dominates \((P')^\vee_s\).
Since \(\lambda_{P'}\) is a homeomorphism, \(\lambda_{P'}(U)\) is locally closed
of dimension \(\dim U\).
Hence, by \eqref{eq:U}, we have
\[
 \begin{aligned}
 \dim\pSS_{(P')^\vee}\bigl(\Rad(i_*\F)\bigr)_\xi
 &\geq\dim\bigl(\overline{\lambda_{P'}(U)}\bigr)_\xi\\
 &=\dim U-N_3>0.
 \end{aligned}
\]
This contradicts Lemma~\ref{lem:generic-fibre}.
\end{proof}

\section{Proof of Theorem~\ref{thm:generic}}\label{sec:generic}
 
In this section, we prove Theorem~\ref{thm:generic}
by establishing Lemma~\ref{lem:existence-of-T} and Proposition~\ref{prop:detecting-regularity} 
of the introduction.

We first recall some results from ramification
theory and prove a regularity criterion
(Proposition~\ref{prop:localcriterion}), which will be used in the proof of Proposition~\ref{prop:detecting-regularity}.

\subsection{Ramification theory}\label{sub:ramification}

Let \(K\) be a henselian discrete valuation field with residue field
\(\kappa\) of characteristic \(p>0\). Fix an algebraic closure
\(\overline K\) of \(K\) and denote its residue field by
\(\overline\kappa\). 

Let \(L\subseteq\overline K\) be a finite Galois
extension of \(K\) with Galois group \(G\).

For \(1\ne\sigma\in G\), put
\[
 i_{L/K}(\sigma)=\min_{a\in\OO_L}v_L(\sigma a-a),
\]
where \(v_L\) is the normalized valuation of \(L\). If \(L/K\) is
totally ramified\footnote{This means that \(e(L/K)=[L:K]\).} and \(z\) is a uniformizer of \(L\), then
\[
 i_{L/K}(\sigma)=v_L(\sigma z-z)
\]
since \(\OO_L=\OO_K[z]\).

Let \((G^r)_{r\in\mathbf Q_{>0}}\) denote the non-logarithmic
upper ramification filtration of Abbes and Saito. Put
\[
 G^{r+}=\bigcup_{s>r}G^s,\qquad \Gr^rG=G^r/G^{r+}.
\]
The groups \(G^1\) and \(G^{1+}\) are the inertia group and the wild
inertia group, respectively \cite[Theorem~4.1.1(4)]{Graded}.

We will use the following observation twice. Suppose that \(L/K\)
is totally ramified. For \(1\ne\sigma\in G^{1+}\) and
\(0\ne w\in\m_L\), we have
\begin{equation}\label{eq:valineq}
 v_L(\sigma w-w)\geq v_L(w)+i_{L/K}(\sigma)-1,
 \qquad\text{with equality if }p\nmid v_L(w).
\end{equation}
Indeed, write \(w=z^j u\) with \(z\) a uniformizer and
\(u\in\OO_L^\times\), and put \(i=i_{L/K}(\sigma)\).
The action of the \(p\)-group \(G^{1+}\) on
\(\m_L/\m_L^2\) is trivial, so \(v_L(\sigma z/z-1)=i-1>0\).
Since \(\sigma u/u\equiv1\pmod{\m_L^i}\), we obtain
\[
 \frac{\sigma w}{w}-1
 =\left(\frac{\sigma z}{z}\right)^j\frac{\sigma u}{u}-1
 \equiv j\left(\frac{\sigma z}{z}-1\right)\pmod{\m_L^i}.
\]

Let \(v\) be the extension to \(\overline K\) of the normalized
valuation of \(K\). For \(r\in\mathbf Q_{>1}\), put
\[
 \m_{\overline K}^{\,r}=\{a\in\overline K\mid v(a)\geq r\},\qquad
 \m_{\overline K}^{\,r+}=\{a\in\overline K\mid v(a)>r\}.
\]
By \cite[Corollary~4.3.4(1), (4.20)]{Graded}, the group \(\Gr^rG\)
is an \(\Fp\)-vector space and there is a canonical injection
\[
 \chform_r\colon\Hom(\Gr^rG,\Fp)\hookrightarrow
 \Hom_{\overline\kappa}\bigl(
 \m_{\overline K}^{\,r}/\m_{\overline K}^{\,r+},
 H_1(\mathbb L_{\overline\kappa/\OO_K})\bigr)
\]
called the characteristic form. Since
\(\m_{\overline K}^{\,r}/\m_{\overline K}^{\,r+}\) is one-dimensional
over \(\overline\kappa\), the image of \(\chform_r(\chi)\) is a line for every non-zero \(\chi\in\Hom(\Gr^rG,\Fp)\).

\begin{lemma}\label{lem:indexone-ram}
Let \(K'/K\) be an extension of henselian discrete valuation fields of
ramification index \(1\), and let \(\kappa'\) be the residue field of
\(K'\). Fix a \(K\)-embedding \(\overline K\hookrightarrow\overline{K'}\)
and identify \(G'=\operatorname{Gal}(LK'/K')\) with a subgroup of \(G\)
by restriction. Assume that the restriction of the canonical map
\[
 H_1(\mathbb L_{\overline\kappa/\OO_K})
 \longrightarrow H_1(\mathbb L_{\overline{\kappa'}/\OO_{K'}})
\]
to \(\operatorname{im}\chform_r(\chi)\) is non-zero for every
\(r\in\mathbf Q_{>1}\) and every non-zero \(\chi\in\Hom(\Gr^rG,\Fp)\).
Then the following assertions hold.
\begin{enumerate}
\item[\textup{(i)}] We have \(G'{}^r=G^r\) for every \(r\geq 1\).
If \(G=G^1\), then \(G'=G\) and \(L\otimes_K K'\) is a field.
\item[\textup{(ii)}] Assume that \(G=G^1\) and that \(\kappa'\) is perfect.
Then \(LK'/K'\) is totally ramified with Galois group \(G\).
For every \(1\ne\sigma\in G\), the integer \(i_{LK'/K'}(\sigma)\)
is independent of the choice of \(K'\).
\end{enumerate}
\end{lemma}

\begin{proof}
\textup{(i)} By \cite[(4.3)]{Graded}, we have \(G'{}^r\subseteq G^r\)
for all \(r\geq 1\). For \(r>1\), the functoriality of the characteristic
form \cite[(4.19)--(4.20)]{Graded} gives a commutative diagram
\[
\begin{array}{@{}ccc@{}}
 \Hom(\Gr^rG,\Fp)
 &\xrightarrow{\ \chform_r\ }&
 \Hom_{\overline\kappa}\bigl(
 \m_{\overline K}^{\,r}/\m_{\overline K}^{\,r+},
 H_1(\mathbb L_{\overline\kappa/\OO_K})\bigr)\\[2pt]
 \big\downarrow && \big\downarrow\\[2pt]
 \Hom(\Gr^rG',\Fp)
 &\xrightarrow{\ \chform'_r\ }&
 \Hom_{\overline{\kappa'}}\bigl(
 \m_{\overline{K'}}^{\,r}/\m_{\overline{K'}}^{\,r+},
 H_1(\mathbb L_{\overline{\kappa'}/\OO_{K'}})\bigr).
\end{array}
\]
Since \(e(K'/K)=1\), the natural map
\[
 \bigl(\m_{\overline K}^{\,r}/\m_{\overline K}^{\,r+}\bigr)
 \otimes_{\overline\kappa}\overline{\kappa'}
 \longrightarrow
 \m_{\overline{K'}}^{\,r}/\m_{\overline{K'}}^{\,r+}
\]
is an isomorphism. Thus, by assumption, the right vertical arrow
sends \(\chform_r(\chi)\) to a non-zero element whenever \(\chi\ne 0\).
Hence the left vertical arrow is injective. By duality,
\(\Gr^rG'\to\Gr^rG\) is surjective, so \(G^r=G'{}^rG^{r+}\).
Descending induction on the finitely many breaks of \(G\)
\cite[Theorem~4.1.1(2)]{Graded} gives \(G'{}^r=G^r\) for all \(r>1\).

For \(r=1\), put \(M=L^{G'{}^1}\).
Since \(G^{1+}=G'{}^{1+}\subseteq G'{}^1\), the extension
\(M/K\) is tame. Since \(MK'\) is contained in the maximal unramified
subextension of \(LK'/K'\), we have
\[
 e(M/K)\mid e(MK'/K)=e(MK'/K')e(K'/K)=1.
\]
Thus \(M/K\) is unramified, whence \(G^1=G'{}^1\).
If \(G=G^1\), this gives \(G'=G\), so \(L\otimes_K K'\) is a field.

\textup{(ii)} By \textup{(i)}, we have \(G'=G'{}^1=G\).
Hence the residue extension of \(LK'/K'\) is purely inseparable.
Since \(\kappa'\) is perfect, this extension is trivial, and
\(LK'/K'\) is totally ramified.

Passing to the completion of \(K'\) preserves \(i_{LK'/K'}(\sigma)\),
since a uniformizer of \(LK'\) remains a uniformizer. It also preserves
\(G'{}^r\) for \(r>1\) by
\cite[Lemma~4.2.1 and Corollary~4.2.6]{Graded}.
Thus, by \cite[Proposition~3.7(3)]{AS} and \textup{(i)}, the classical
upper numbering ramification groups satisfy
\begin{equation}\label{eq:classical-upper}
 G_{\mathrm{cl}}^{r-1}(LK'/K')=G'{}^r=G^r\qquad(r\geq 1).
\end{equation}

By Herbrand's formula \cite[\S6.1]{AS}, the upper numbering
determines the lower numbering. Hence \eqref{eq:classical-upper}
determines \(i_{LK'/K'}(\sigma)\) for every \(1\ne\sigma\in G\),
independently of \(K'\).
\end{proof}

\begin{lemma}\label{lem:finite-stage-ram}
Let \(K=K_0\subseteq K_1\subseteq\cdots\) be a tower of henselian
discrete valuation fields with a common uniformizer \(\pi\). Put
\(K_\infty=\bigcup_{N\geq 0}K_N\) and fix a \(K\)-embedding
\(\overline K\hookrightarrow\overline{K_\infty}\).
Then \(\OO_{K_\infty}=\bigcup_{N\geq 0}\OO_{K_N}\) is a henselian
discrete valuation ring with uniformizer \(\pi\).

Assume that \(LK_\infty/K_\infty\) is a totally ramified extension of degree
\(|G|\). Then for all sufficiently large \(N\), the extension
\(LK_N/K_N\) is totally ramified of degree \(|G|\) and
\[
 i_{LK_N/K_N}(\sigma)=i_{LK_\infty/K_\infty}(\sigma)
 \qquad(1\ne\sigma\in G).
\]
\end{lemma}

\begin{proof}
The union of the valuation rings has value group \(\Z\) and
uniformizer \(\pi\), and Hensel's lemma holds in the union since
it holds at each finite stage.

Normalize \(v\) by \(v(\pi)=1\) and choose a uniformizer \(z\)
of \(LK_\infty\). For all sufficiently large \(N\) we have
\(z\in LK_N\). Since \(v(z)=1/|G|\), we get
\[
 |G|\leq e(LK_N/K_N)\leq[LK_N:K_N]\leq|G|.
\]
Thus \(z\) is a uniformizer of both fields, and
\[
 i_{LK_N/K_N}(\sigma)=|G|\,v(\sigma z-z)
 =i_{LK_\infty/K_\infty}(\sigma).
 \qedhere
\]
\end{proof}

\begin{lemma}\label{lem:tame-base-change}
Assume that \(L/K\) is totally ramified and put \(P=G^{1+}\).
Let \(K'\subseteq\overline K\) be a finite extension of \(L^P\)
with \(e=e(K'/L^P)\) prime to \(p\).
Then \(LK'/K'\) is totally ramified and restriction induces an
isomorphism \(\operatorname{Gal}(LK'/K')\xrightarrow{\sim}P\).
For every \(1\ne\sigma\in P\), we have
\begin{equation}\label{eq:tame-base-change}
 i_{LK'/K'}(\sigma)-1=e\bigl(i_{L/K}(\sigma)-1\bigr).
\end{equation}
\end{lemma}

\begin{proof}
In the diagram
\[
 \xymatrix@C=3em@R=1.4em{
 L\ar[r]&LK'\\
 L^P\ar[u]^{|P|}\ar[r]_e&K'\ar[u]
 }
 \qquad
 |P|\,e(LK'/L)=e\cdot e(LK'/K'),
\]
the labels denote ramification indices. Since \(e\) is prime
to \(|P|\), we have
\[
 |P|\mid e(LK'/K')\leq[LK':K']\leq[L:L^P]=|P|.
\]
Thus \(LK'/K'\) is totally ramified with Galois group \(P\),
and \(e(LK'/L)=e\).

Let \(z\) be a uniformizer of \(L\). Since \(v_{LK'}(z)=e\)
is prime to \(p\), equality holds in \eqref{eq:valineq} for
\(LK'/K'\) and \(w=z\). Hence
\[
 e+i_{LK'/K'}(\sigma)-1
 =v_{LK'}(\sigma z-z)=e\,i_{L/K}(\sigma).
 \qedhere
\]
\end{proof}

\subsubsection{Eisenstein algebras}\label{subsub:Eisenstein}

Let \(A\) be a regular local ring and let \(I\subsetneq A\) be an invertible ideal such that $A/I$ is regular. Since $A$ is local, $I$ is principal. Fix a generator $\varpi$ of $I$. 

\begin{definition}\label{def:ET}
A finite free \(A\)-algebra \(\widetilde A\) of rank \(n\geq1\)
is \emph{of Eisenstein type} with respect to \(I\) if there exists an invertible ideal $J\subset \widetilde A$ such that
\[
 I\widetilde A=J^n,\qquad
 A/I\iso\widetilde A/J. 
\]
\end{definition}
\begin{lemma}\label{lem:Eis}
Let \(\widetilde A\) be a finite free \(A\)-algebra of
rank \(n\geq1\). The following conditions are equivalent.
\begin{enumerate}
 \item \(\widetilde A\) is of Eisenstein type with respect to \(I\).
 \item There exist \(z\in\widetilde A\) and
 \(a_0,\ldots,a_{n-1}\in A\) with \(a_0\in A^\times\)
 such that
 \[
  z^n+\varpi(a_{n-1}z^{n-1}+\cdots+a_0)=0.
 \]
\end{enumerate}
If these conditions hold, then \(\widetilde A\) is a
regular local ring and the ideal \(J\) in
Definition~\ref{def:ET} is uniquely determined by
\[
 J=\sqrt{I\widetilde A}.
\]
Moreover, for \(z\) and \(a_0,\ldots,a_{n-1}\) as in
\textup{(2)}, \(z\) is a regular parameter generating \(J\),
and the induced \(A\)-algebra homomorphism
\[
 A[t]/\bigl(t^n+\varpi(a_{n-1}t^{n-1}+\cdots+a_0)\bigr)
 \longrightarrow\widetilde A,\qquad t\longmapsto z
\]
is an isomorphism.
\end{lemma}

\begin{proof}
Suppose that \textup{(1)} holds and let \(J\) be as in
Definition~\ref{def:ET}.
Since \(\widetilde A\) is finite over \(A\) and
\(J^n=I\widetilde A\), every maximal ideal of
\(\widetilde A\) contains \(J\).
As \(\widetilde A/J\simeq A/I\) is local,
\(\widetilde A\) is local as well.
Hence the invertible ideal \(J\) is principal.
Choose a generator \(z\) of \(J\).
Then
\[
 \varpi\in z^n\widetilde A^\times,\qquad
 A/(\varpi)\iso\widetilde A/(z).
\]
It follows that
\[
 \widetilde A=A+z\widetilde A
 =\sum_{i=0}^{n-1}Az^i+z^n\widetilde A
 =\sum_{i=0}^{n-1}Az^i+\varpi\widetilde A.
\]
By Nakayama's lemma, \(1,z,\ldots,z^{n-1}\) form an
\(A\)-basis of \(\widetilde A\).
Write
\[
 -z^n/\varpi=\sum_{i=0}^{n-1}a_i z^i
 \in\widetilde A^\times.
\]
Reduction modulo \(z\) gives \(a_0\in A^\times\).
This proves \textup{(2)}.

Conversely, suppose that \textup{(2)} holds and put
\[
 B=A[t]/\bigl(t^n+\varpi(a_{n-1}t^{n-1}+\cdots+a_0)\bigr).
\]
Since \(B\) is finite over \(A\) and
\[
 B/\m_A B\simeq(A/\m_A)[t]/(t^n),
\]
it is local with maximal ideal \(\m_A B+(t)\).
Thus \(\sum_{i=0}^{n-1}a_i t^i\) is a unit in \(B\),
and we have
\[
 \varpi\in t^n B^\times,\qquad
 A/(\varpi)\iso B/(t).
\]
Since \(\varpi\) is a nonzerodivisor in \(B\), so is \(t\).
As \(B/(t)\) is regular, \(B\) is regular and \(t\) is
a regular parameter.

We claim that the homomorphism
\[
 B\longrightarrow\widetilde A,\qquad t\longmapsto z
\]
is an isomorphism.
Since \(B\) is a domain, \(B\otimes_A\Frac A\) is a field.
As both \(B\) and \(\widetilde A\) are finite free of rank
\(n\) over \(A\), the homomorphism becomes an isomorphism
after tensoring with \(\Frac A\).
Thus
\[
 B\subseteq\widetilde A\subseteq\Frac B.
\]
Since \(B\) is normal and \(\widetilde A\) is integral
over \(B\), we conclude that \(B=\widetilde A\).
In particular, \textup{(1)} holds with \(J=z\widetilde A\).

Finally, since \(A/I\) is reduced, any ideal \(J\)
satisfying the conditions in Definition~\ref{def:ET}
necessarily satisfies
\[
 J=\sqrt{I\widetilde A}.
\]
This proves the uniqueness of \(J\).
\end{proof}
\begin{lemma}\label{lem: st hens}
Let $A^{\sh}$ denote the strict henselization of $A$. 
    Let \(\widetilde A\) be an \(A\)-algebra. Then $\widetilde A$ is of Eisenstein type with respect to $I$ if and only if the $A^{\sh}$-algebra $\widetilde A\otimes_AA^{\sh}$ is of Eisenstein type with respect to $I A^{\sh}$. 
\end{lemma}
\begin{proof}
The ``only if'' part follows immediately from the definition.

Conversely, put \(J=\sqrt{I\widetilde A}\).
Since \(A\to A^{\sh}\) is ind-\'etale and
\(\widetilde A/J\) is reduced, the ring
\((\widetilde A/J)\otimes_A A^{\sh}\) is reduced.
Hence
\[
 J\otimes_A A^{\sh}
 =\sqrt{I(\widetilde A\otimes_A A^{\sh})}.
\]
By faithfully flat descent, $\widetilde A$ is a finite free $A$-algebra. Let \(n\) be its rank. By Lemma~\ref{lem:Eis}, the ideal \(J\otimes_A A^{\sh}\)
is invertible and satisfies
\[
 (J\otimes_A A^{\sh})^n
 =I(\widetilde A\otimes_A A^{\sh}),\qquad
 A^{\sh}/IA^{\sh}
 \iso(\widetilde A/J)\otimes_A A^{\sh}.
\]
By faithful flatness of \(A\to A^{\sh}\), it follows that
\(J\) is invertible and
\[
 J^n=I\widetilde A,\qquad
 A/I\iso\widetilde A/J.
 \qedhere
\]
\end{proof}

A main result of this subsection is the following.

\begin{proposition}
\label{prop:localcriterion}
Assume that 
\(p\in\varpi^e A^\times\) for some \(e>0\). Consider the two traits
\[
 \xymatrix@C=2.4em{
 \Spec D_{\varpi}\ar[r]&\Spec A&\Spec D_0\ar[l]
 }
 \qquad D_{\varpi}=(A_{(\varpi)})^h,
\]
where \(A\to D_0\) is local and \(D_0\) is a henselian discrete
valuation ring with uniformizer \(\varpi\).

Let \(G\) be a finite group  and let
\(\mathcal U\to\Spec A[1/\varpi]\) be a finite \'etale connected \(G\)-torsor.
For \(a=\varpi,0\), suppose that
\[
 \mathcal U\times_{\Spec A}\Spec\Frac D_a\simeq\Spec L_a,
\]
where \(L_a/\Frac D_a\) is a totally ramified field extension.
Write \(i_a(\sigma)=i_{L_a/\Frac D_a}(\sigma)\).
If
\[
 i_\varpi(\sigma)=i_0(\sigma)
 \qquad(1\ne\sigma\in G),
\]
then the normalization \(\widetilde A\) of \(A\) in \(\mathcal U\)
is of Eisenstein type with respect to \(I\).
In particular, \(\widetilde A\) is regular local and finite free
of rank \(|G|\) over \(A\).
\end{proposition}

\begin{proof}
\emph{Reduction to the case of prime order.}
We argue by induction on \(|G|\), the case \(|G|=1\) being clear.
Since \(L_\varpi/\Frac D_\varpi\) is totally ramified, its inertia
group is \(G\). Thus \(G\) is solvable. 

Suppose that \(|G|\) is composite. Choose a normal subgroup
\(H\subset G\) of prime index \(r\) and factor the torsor as
\[
 \xymatrix@C=2.6em{
 \mathcal U\ar[r]^-H&\mathcal U/H\ar[r]^-{G/H}
 &\Spec A[1/\varpi].
 }
\]
By \cite[Ch.~IV, \S1, Prop.~3]{Serre}, we have
\[
 i_{L_a^H/\Frac D_a}(\sigma H)
 =\frac{1}{|H|}\sum_{\gamma\in H}i_a(\sigma\gamma)
 \qquad(\sigma\in G\setminus H).
\]
Thus the hypothesis on the \(i_a\) passes to \(G/H\).
Let \(A'\) be the normalization of \(A\) in \(\mathcal U/H\).
By induction and Lemma~\ref{lem:Eis}, we have \(A'=A[z']\)
for a regular parameter \(z'\) of \(A'\) such that
\[
 \varpi\in(z')^r(A')^\times,\qquad
 A/I\iso A'/(z').
\]
In particular, \(p\in(z')^{er}(A')^\times\).

For \(a=\varpi,0\), the equation for \(z'\) remains Eisenstein over \(D_a\) since \(\varpi\) is a uniformizer of \(D_a\). Hence \(A'\otimes_A D_a\) is a henselian discrete valuation ring with uniformizer \(z'\) and fraction field \(L_a^H\). Moreover,
\[
 A'\otimes_A D_\varpi\simeq(A'_{(z')})^h
\]
since \((z')\) is the unique prime above \((\varpi)\).
For \(1\ne\sigma\in H\), we have
\[
 i_{L_\varpi/L_\varpi^H}(\sigma)
 =i_\varpi(\sigma)=i_0(\sigma)
 =i_{L_0/L_0^H}(\sigma).
\]
Applying induction to the \(H\)-torsor
\(\mathcal U\to\mathcal U/H=\Spec A'[1/z']\),
we find that \(\widetilde A\) is finite free of rank \(|H|\)
over \(A'\) and that some invertible ideal \(J\subset\widetilde A\)
satisfies
\[
 J^{|H|}=z'\widetilde A,\qquad A'/(z')\iso\widetilde A/J.
\]
Thus \(\widetilde A\) is finite free of rank \(|G|\) over \(A\) and
\[
 J^{|G|}=I\widetilde A,\qquad A/I\iso\widetilde A/J.
\]

\smallskip
\noindent\emph{The case of prime order.}
Assume now that \(|G|=r\) is prime.
We may assume that \(A\) is strictly henselian.
Indeed, choosing compatible geometric points, consider the
commutative diagram
\[
 \xymatrix@C=2.5em@R=1.8em{
 \Spec\bigl((A^{\sh})_{(\varpi)}\bigr)^h
 \ar[r]\ar[d]&
 \Spec A^{\sh}\ar[d]&
 \Spec D_0^{\sh}\ar[l]\ar[d]\\
 \Spec D_\varpi\ar[r]&
 \Spec A&
 \Spec D_0.\ar[l]
 }
\]
Since both extensions of traits have ramification index one,
the Eisenstein polynomial of a uniformizer of \(L_a\)
remains Eisenstein after base change. Thus both extensions remain totally ramified after base change, and the integers \(i_a(\sigma)\) are unchanged.

Since normalization commutes with ind-\'etale base change,
the assertion for \(A\) follows from that for \(A^{\sh}\) by Lemma~\ref{lem: st hens}. 

\smallskip
\noindent\emph{A norm condition.}
Write \(v_a\) for the normalized valuation of \(L_a\).
It suffices to find a function \(z\) on \(\mathcal U\) such that
\[
 \prod_{\gamma\in G}\gamma z\in\varpi A^\times.
\]
Indeed, since $L_\varpi/\Frac D_\varpi$ is totally ramified of degree $|G|$, we have \(v_\varpi(z)=1\).
All the nonleading coefficients of
\(\prod_{\gamma\in G}(t-\gamma z)\) belong to \(A[1/\varpi]\)
and have positive \(v_\varpi\)-valuation, hence lie in
\[
 A[1/\varpi]\cap\varpi A_{(\varpi)}=\varpi A.
\]
The polynomial is therefore Eisenstein at \((\varpi)\), hence
irreducible over \(\Frac A\). Thus \(A[z]\) is finite free of rank
\(r\) over \(A\) and has the same fraction field as \(\widetilde A\).
By Lemma~\ref{lem:Eis}, \(A[z]\) is of Eisenstein type and is
normal, so \(A[z]=\widetilde A\).

\smallskip
\noindent\emph{Adjoining a primitive root of unity.}
We may further assume that \(A\) contains a primitive \(r\)-th
root of unity. This is automatic if \(r\ne p\), since \(A\)
is now strictly henselian. If \(r=p\), put
\[
  B=A[\tau]/(\tau^{p-1}-\varpi),\qquad
 \mathcal U'=\mathcal U\times_{\Spec A}\Spec B.
\]
By Lemma~\ref{lem:Eis}, \(B\) is a regular local ring with
regular parameter \(\tau\). It is strictly henselian and contains
a primitive \(p\)-th root of unity. Indeed, since \(p\in\tau^{(p-1)e}B^\times\), we have
\[
 \frac{(1+\tau^e t)^p-1}{\tau^{ep}t}
 \equiv t^{p-1}+\frac{p}{\varpi^e}\pmod{\tau B[t]}.
\]
The polynomial on the left has a simple nonzero root modulo
the maximal ideal of \(B\). By Hensel's lemma it has a root
\(b\in B^\times\), so \(1+\tau^e b\) is a primitive \(p\)-th
root of unity.

The homomorphisms \(A\to D_a\) extend to
\(B\to D_a[\tau]\), where \(\tau^{p-1}=\varpi\).
As above, we have
\[
 D_\varpi[\tau]\simeq(B_{(\tau)})^h,
\]
and the map \(B\to D_0[\tau]\) is local. By Lemma~\ref{lem:tame-base-change},
the extensions \(L_a(\tau)/\Frac(D_a[\tau])\) are totally
ramified of degree \(p\) and
\[
 i_{L_a(\tau)/\Frac(D_a[\tau])}(\sigma)-1
 =(p-1)\bigl(i_a(\sigma)-1\bigr)
 \qquad(1\ne\sigma\in G).
\]
Thus the hypotheses hold over \(B\) with \(\tau\) in place of
\(\varpi\). Given a function \(z'\) on \(\mathcal U'\) with
\(\prod_{\gamma\in G}\gamma z'\in\tau B^\times\), put
\(z=\operatorname{N}_{\mathcal U'/\mathcal U}(z')\).
By transitivity of norms and
\(\operatorname{N}_{B/A}(\tau)=(-1)^{p-2}\varpi\), we have
\[
 \prod_{\gamma\in G}\gamma z
 =\operatorname{N}_{B/A}\Bigl(\prod_{\gamma\in G}\gamma z'\Bigr)
 \in\varpi A^\times.
\]
This proves the reduction.

\smallskip
\noindent\emph{The Kummer equation.}
Fix a primitive \(r\)-th root of unity \(\zeta\in A\) and
identify \(G\) with \(\mu_r\) over \(\Spec A[1/\varpi]\).
Since \(A\) is factorial, we have
\[
 \operatorname{Pic}(A[1/\varpi])=0,\qquad
 A[1/\varpi]^\times=\varpi^{\Z}A^\times.
\]
Thus the Kummer sequence gives an equation for \(\mathcal U\)
\[
 y^r=\varpi^{n_0}u,\qquad 0\leq n_0<r,\quad u\in A^\times.
\]
If \(n_0>0\), choose integers \(s,c\) with \(sn_0-rc=1\).
Then \(z=y^s/\varpi^c\) satisfies
\[
 \prod_{\gamma\in G}\gamma z
 =(-1)^{(r-1)s}\varpi u^s\in\varpi A^\times,
\]
as required. 

Suppose now that \(n_0=0\).
If \(r\ne p\), every unit of \(A\) is an \(r\)-th power
since \(A\) is strictly henselian.
Thus \(\mathcal U\) would be trivial, contradicting its
connectedness.
Hence \(r=p\) and \(y^p=u\).

Choose \(\sigma\in G\) with \(\sigma y=\zeta y\).
Since \(v_a(\varpi)=p\) and \(y\) is a unit, for each \(b\in A\)
and \(a=\varpi,0\) we have
\begin{equation}\label{eq:kummer-bound}
 v_a(y-b)\leq v_a\bigl(\sigma(y-b)-(y-b)\bigr)
 =v_a((\zeta-1)y)=\frac{pe}{p-1}.
\end{equation}
We may therefore choose \(b\in A\) maximizing \(n=v_\varpi(y-b)\).
Put \(w=y-b\). Since $L_a/\Frac D_a$ is totally ramified, \(v_a(w)\) is the valuation in \(D_a\)
of the image of $\prod_{\gamma\in G}\gamma w$. Since \(v_\varpi(w)=n\), we may write
\begin{equation}\label{eq:kummer-lift}
 \prod_{\gamma\in G}\gamma w
 =\varpi^n\vartheta,\qquad
 \vartheta\in A[1/\varpi]\cap A_{(\varpi)}^\times
 =A\setminus\varpi A.
\end{equation}

We claim that \(p\nmid n\). Otherwise put
\(x=w/\varpi^{n/p}\in\OO_{L_\varpi}^\times\).
Since $L_\varpi/\Frac D_\varpi$ is totally ramified, we have \(\bar x\in\Frac(A/I)\) and
\[
 \bar x^p=\overline{\prod_{\gamma\in G}\gamma x}
 =\bar\vartheta.
\]
Since \(A/I\) is normal, \(\bar x\in A/I\).
For any lift \(b'\in A\) of \(\bar x\), we get
\[
 v_\varpi\bigl(y-(b+\varpi^{n/p}b')\bigr)
 =n+v_\varpi(x-b')>n,
\]
contrary to the choice of \(b\). Thus \(p\nmid n\) and \(n>0\).

\smallskip
\noindent\emph{Comparison of the two traits.}
By \eqref{eq:kummer-lift}, we have
\(v_0(w)=n+\operatorname{ord}_{D_0}(\vartheta)\).
Since \(\sigma w-w=(\zeta-1)y\) on both traits,
\eqref{eq:kummer-bound} and \eqref{eq:valineq},
with equality in the latter for \(a=\varpi\), give
\[
 \begin{aligned}
 n+i_\varpi(\sigma)-1
 &=v_\varpi(\sigma w-w)=\frac{pe}{p-1}=v_0(\sigma w-w)\\
 &\geq n+\operatorname{ord}_{D_0}(\vartheta)+i_0(\sigma)-1.
 \end{aligned}
\]
Since \(i_\varpi(\sigma)=i_0(\sigma)\), we must have $\operatorname{ord}_{D_0}(\vartheta)=0$. Since \(A\to D_0\) is local, we obtain \(\vartheta\in A^\times\).
Choose integers \(s\geq1\) and \(c\geq0\) with \(sn-pc=1\). Then
\[
 z=\frac{w^s}{\varpi^c},\qquad
 \prod_{\gamma\in G}\gamma z=\varpi\vartheta^s\in\varpi A^\times.
 \qedhere
\]
\end{proof}

\subsection{Setup}\label{sub:setup}\label{sub:directions}

We use the notation of Theorem~\ref{thm:generic}.
Let \(Y_\eta\to X_\eta\) be the connected finite \'etale Galois
cover in the statement and let \(G\) be its inertia group at
\(\bar\xi\). We may assume that 
\(\bar\xi=\Spec\overline{\kappa(\xi)}\).

\smallskip
\noindent\emph{Localization at \(\bar\xi\).}
Choose a connected component of
\[
 Y_\eta\times_{X_\eta}\Spec\Frac\OO^{\sh}_{X,\bar\xi}
\]
with stabilizer \(G\). By finite presentation, this component
and its \(G\)-action descend to the generic fibre of an \'etale
neighbourhood of \(\bar\xi\).
By Corollary~\ref{cor:etale}, we may replace \(X\) by this
neighbourhood. We again write \(Y_\eta\to X_\eta\) for the
resulting \(G\)-torsor, which still trivializes \(\LL\).

After shrinking \(X\) around \(\xi\), we may assume that \(X\)
is affine, that \(X\) and \(X_s\) are integral and that \(X\)
admits \'etale coordinates \(x_1,\ldots,x_m\) over \(S\).
If \(m=0\), then \(E_X=L_X\) by \eqref{eq:FW}, and the theorem
follows. We henceforth assume \(m\geq1\).

We retain the notation \(\xi,\bar\xi\) and put
\[
 \OO_K=\OO^h_{X,\xi},\qquad K=\Frac\OO_K,\qquad
 \kappa=\kappa(\xi),\qquad \bar\xi=\Spec\overline\kappa.
\]
Since \(Y_\eta\) remains connected over
\(\Frac\OO^{\sh}_{X,\bar\xi}\), we have
\[
 Y_\eta\times_{X_\eta}\Spec K=\Spec L
\]
for a finite Galois extension \(L/K\) with
\[
 \operatorname{Gal}(L/K)=G=G^1.
\]

Let \(Y\) be the normalization of \(X\) in \(Y_\eta\).
Since \(G=G^1\), there is a unique point of \(Y\) above \(\xi\),
and its residue field is purely inseparable over \(\kappa\). Since \(Y\to X\) is finite, we may shrink \(X\) around \(\xi\)
so that \(Y\) and \((Y_s)_{\red}\) are regular and \((Y_s)_{\red}\to X_s\) is a universal homeomorphism.

\smallskip
\noindent\emph{Characteristic directions.}

By \cite[(4.15) and Proposition~4.11]{FW},
we have canonical isomorphisms
\begin{equation}\label{eq:FW-H1}
 E_{X,\bar\xi}
 \simeq F\Omega^1_{\OO_K}\otimes_{\OO_K}\overline\kappa
 \simeq F_{\overline\kappa}^*H_1(\mathbb L_{\overline\kappa/\OO_K}).
\end{equation}
For \(r>1\) and \(0\ne\chi\in\Hom(\Gr^rG,\Fp)\), write
\[
 (\operatorname{im}\chform_r(\chi))^{(p)}
 :=F_{\overline\kappa}^*(\operatorname{im}\chform_r(\chi))
 \subseteq E_{X,\bar\xi}.
\]
Let \(\Delta\) be the finite set of lines
\[
 \Delta=\{L_{X,\bar\xi}\}\cup
 \bigl\{(\operatorname{im}\chform_r(\chi))^{(p)}
 \mid r>1,\ 0\ne\chi\in\Hom(\Gr^rG,\Fp)\bigr\}
 \subseteq\PP(E_{X,\bar\xi}).
\]
Since \(\SSupp_X(j_!\LL)_{\bar\xi}\) is conical, the inclusion
in Theorem~\ref{thm:generic} is equivalent to
\begin{equation}\label{eq:directions}
 (\pSS_X(j_!\LL))_{\bar\xi}\subseteq\Delta.
\end{equation}

Let \(K'/K\) be an extension of henselian discrete valuation
fields of ramification index one. Assume that the residue field
\(\kappa'\) of \(K'\) is perfect and choose compatible algebraic
closures.
By functoriality of \eqref{eq:FW-H1}, the natural map
\begin{equation}\label{eq:FW-trait}
 E_{X,\bar\xi}\longrightarrow
 F\Omega^1_{\OO_{K'}}\otimes_{\OO_{K'}}\overline{\kappa'}
 =\overline{\kappa'}\,\omega(\pi)
\end{equation}
is the Frobenius pullback of the map on \(H_1\) in
Lemma~\ref{lem:indexone-ram}. Thus
Lemma~\ref{lem:indexone-ram}\textup{(ii)} applies whenever
\eqref{eq:FW-trait} is nonzero on every line in \(\Delta\).

\smallskip
\noindent\emph{The tame summand.}
Let \(V\) be the \(G\)-representation corresponding to \(\LL\)
and put \(P=G^{1+}\). Since \(P\) is a normal \(p\)-subgroup of
\(G\), we have a decomposition of \(G\)-representations
\[
 V=V^P\oplus(1-e_P)V,\qquad
 e_P=\frac{1}{|P|}\sum_{\sigma\in P}\sigma .
\]
Let \(\LL_{\mathrm t}\) be the summand of \(\LL\) corresponding
to \(V^P\), and let \(f_X\colon X\to S\) be the structure morphism.
Since \(R\) and \(\OO^{\sh}_{X,\bar\xi}\) are strictly henselian
discrete valuation rings with common uniformizer \(\pi\), the map
\[
 \Spec\Frac\OO^{\sh}_{X,\bar\xi}\longrightarrow\eta
\]
induces an isomorphism on tame inertia groups.
Thus, as \(\LL_{\mathrm t}\) is tamely ramified at \(\xi\), we have
\(\LL_{\mathrm t}\simeq f_{X,\eta}^*\mathcal M\) over
\(\Frac\OO^{\sh}_{X,\bar\xi}\) for some locally constant
constructible sheaf \(\mathcal M\) on \(\eta\).

This isomorphism descends to the generic fibre of an \'etale
neighbourhood of \(\bar\xi\). Writing
\(j_S\colon\eta\hookrightarrow S\) for the inclusion, we obtain
by Corollary~\ref{cor:etale} and \eqref{eq:operations}
\[
 \SSupp_X(j_!\LL_{\mathrm t})_{\bar\xi}
 =\SSupp_X(f_X^*j_{S!}\mathcal M)_{\bar\xi}
 \subseteq L_{X,\bar\xi}.
\]
Since \(L_{X,\bar\xi}\in\Delta\), this proves \eqref{eq:directions}
for \(\LL_{\mathrm t}\). Replacing \(V\) and \(\LL\) by the
complementary summands and keeping \(Y_\eta\), \(G\) and \(\Delta\)
fixed, we may henceforth assume that
\begin{equation}\label{eq:no-invariants}
 V^P=0.
\end{equation}

\smallskip
\noindent\emph{A criterion for \(j_!\LL\)-transversality.}
For a smooth \(S\)-scheme \(U\) equipped with an \(S\)-morphism
\(U\to X\), write \(j_U\colon U_\eta\hookrightarrow U\)
for the inclusion and \(\LL_U\) for the pullback of \(\LL\)
to \(U_\eta\). Let \(\widetilde U\) be the normalization of \(U\)
in \(Y_\eta\times_{X_\eta}U_\eta\). In particular,
\(\widetilde X=Y\).

\begin{lemma}\label{lem:L-tr}
Assume \eqref{eq:no-invariants}. Let \(h\colon W\to X\) be an
\(S\)-morphism of finite type with \(W\) smooth over \(S\).
Suppose that there exists a finite flat morphism
\(g\colon T\to W\) of \(p\)-power degree satisfying the following
conditions.
\begin{enumerate}
 \item \(T\) is smooth over \(S\).
 \item \(\widetilde T\) is regular and the canonical morphism
 \[
  (\widetilde T_s)_{\red}\longrightarrow T_s
 \]
 is a universal homeomorphism.
\end{enumerate}
Then \(h\) is \(j_!\LL\)-transversal.
\end{lemma}

\begin{proof}
\emph{Vanishing on \(X_s\) and \(T_s\).}
We first show that
\[
 (\R j_{U*}\LL_U)|_{U_s}=0
 \qquad(U=X,T).
\]
Consider the commutative diagram
\[
 \xymatrix@C=2.8em@R=1.8em{
 (\widetilde U_s)_{\red}
 \ar@{^{(}->}[r]^{\widetilde i}\ar[d]_u&
 \widetilde U\ar[d]^f&
 \widetilde U_\eta\ar@{_{(}->}[l]_{j_{\widetilde U}}\ar[d]^{f_\eta}\\
 U_s\ar@{^{(}->}[r]_i&U&
 U_\eta.\ar@{_{(}->}[l]^{j_U}
 }
\]
In both cases, \(\widetilde U\) is regular and \(u\) is a
universal homeomorphism. The \(G\)-action on \(\widetilde U_\eta\)
extends to \(\widetilde U\) and is trivial on
\((\widetilde U_s)_{\red}\) since \(u\) is radicial.

Working locally on \(U\), we may assume that \(U\) is affine.
Since \(f\) is a finite, generically \'etale morphism between
regular schemes, absolute purity
\cite[Exp.~XVI, Cor.~3.1.2]{Gabber} gives a \(G\)-equivariant
isomorphism \(\R f^!\Lambda\simeq\Lambda\).
Indeed, equivariance can be checked on the dense open
\(\widetilde U_\eta\), where the isomorphism is the usual one
for \'etale morphisms.
Since \(u\) is finite and induces an equivalence of \'etale
topoi, we have \(\R u^!\simeq u^*\).
Thus, by purity for \(i\), we obtain \(G\)-equivariant isomorphisms
\[
 \R\widetilde i^!\Lambda
 \simeq\R\widetilde i^!\R f^!\Lambda
 \simeq\R u^!\R i^!\Lambda
 \simeq\Lambda(-1)[-2].
\]

Let \(\bar x\) be a geometric point of \(U_s\) with algebraically
closed residue field and let \(\bar y\) be its unique lift to
\((\widetilde U_s)_{\red}\).
The localization triangle gives a \(G\)-equivariant
distinguished triangle
\[
 \xymatrix@C=2em{
 \Lambda(-1)[-2]\ar[r]&\Lambda\ar[r]&
 (\R j_{\widetilde U*}\Lambda)_{\bar y}\ar[r]^-{+1}&{}
 }
\]
with trivial \(G\)-action on the first two terms.
Thus, as \(G\)-modules,
\[
 (\R^b j_{\widetilde U*}\Lambda)_{\bar y}
 \simeq
 \begin{cases}
  \Lambda & b=0,\\
  \Lambda(-1) & b=1,\\
  0 & \text{otherwise},
 \end{cases}
\]
where \(G\) acts trivially on the right.

By proper base change for \(f\), we have
\[
 (\R^b j_{U*}f_{\eta*}\Lambda)_{\bar x}
 \simeq(\R^b j_{\widetilde U*}\Lambda)_{\bar y}.
\]
Since \(\LL_U\) is associated with the \(G\)-torsor \(f_\eta\)
and the representation \(V\), the Cartan--Leray spectral sequence
over \((\Spec\OO^{\sh}_{U,\bar x})_\eta\) takes the form
\[
 E_2^{a,b}
 =H^a\bigl(G,(\R^b j_{\widetilde U*}\Lambda)_{\bar y}
                  \otimes V\bigr)
 \quad\Longrightarrow\quad
 (\R^{a+b}j_{U*}\LL_U)_{\bar x}.
\]
Since \(P\) is normal in \(G\) and \(|P|\) is invertible in
\(\Lambda\), we have
\[
 E_2^{a,b}
 \simeq H^a\bigl(G/P,(\R^b j_{\widetilde U*}\Lambda)_{\bar y}
                       \otimes V^P\bigr)=0
\]
by \eqref{eq:no-invariants}. This proves the vanishing.

\smallskip
\noindent\emph{Descent to \(W\).}
Since \(g_\eta\) is finite flat, the composite
\[
 \xymatrix@C=2.5em{
 \LL_W\ar[r]&g_{\eta*}\LL_T
 \ar[r]^-{\operatorname{Tr}}&\LL_W
 }
\]
is multiplication by \(\deg g\)
\cite[Exp.~XVII, Th.~6.2.3, (Var~4)]{SGA}.
As \(\deg g\) is invertible in \(\Lambda\),
\(\R j_{W*}\LL_W\) is a direct summand of
\[
 \R j_{W*}g_{\eta*}\LL_T\simeq\R g_*\R j_{T*}\LL_T.
\]
By proper base change for \(g\), the latter vanishes on \(W_s\).
We have therefore proved
\[
 j_!\LL\iso\R j_*\LL,\qquad
 j_{W!}\LL_W\iso\R j_{W*}\LL_W.
\]

\smallskip
\noindent\emph{Transversality.}
Working locally on \(W\), we may assume that \(W\) has constant
relative dimension \(a\) over \(S\).
Since \(W_\eta\) and \(X_\eta\) are smooth over \(\eta\)
and \(\LL\) is locally constant, we obtain
\[
 \begin{aligned}
 \R h^!j_!\LL
 &\simeq\R h^!\R j_*\LL
 \simeq\R j_{W*}\R h_\eta^!\LL\\
 &\simeq(\R j_{W*}\LL_W)(a-m)[2(a-m)]\\
 &\simeq(j_{W!}\LL_W)(a-m)[2(a-m)].
 \end{aligned}
\]
Thus both sides of \eqref{eq:comparison} for \(j_!\LL\) vanish
on \(W_s\). On \(W_\eta\), the comparison morphism is an
isomorphism by local constancy of \(\LL\).
Hence \(h\) is \(j_!\LL\)-transversal.
\end{proof}

\subsection{A tower of smooth \texorpdfstring{\(S\)}{S}-schemes}\label{sub:expansions}

It remains to prove Proposition~\ref{prop:detecting-regularity}.
We first construct a tower of smooth \(S\)-schemes
\[
 \cdots\longrightarrow B_{N+1}\longrightarrow B_N
 \longrightarrow\cdots\longrightarrow B_0=X.
\]
For a suitable \(N\), we construct \(\Sigma\) so that the normalization
\(\widetilde B_N\to B_N\) is of Eisenstein type wherever
\(b_N\colon B_N\to X\) is \(\Sigma\)-transversal.
We then lift \(h\colon W\to X\) to \(B_N\) after a finite flat
cover of \(W\) of \(p\)-power degree.

For \(N\geq0\), define \(B_N\) by the cartesian square
\begin{equation}\label{eq:BN}
 \vcenter{\hbox{\(\xymatrix@C=2.8em@R=1.6em{
 B_N\ar[r]^-{(u_{ij})}\ar[d]_{b_N}
 &\A_S^{m(N+1)}\ar[d]\\
 X\ar[r]_-{(x_i)}&\A_S^m
 }\)}}\qquad
 x_i=\sum_{j=0}^N\pi^j u_{ij}^{p^{N-j}}
 \quad(1\leq i\leq m).
\end{equation}
Both horizontal morphisms are \'etale. Thus \(B_N\) is smooth
over \(S\), and \(B_0=X\). On the special fibre the morphism
\[
 B_{N,s}\longrightarrow\A^{mN}_{X_s},\qquad
 (u_{ij})\longmapsto(u_{ij})_{j\geq1}
\]
is given by adjoining \(p^N\)-th roots of the \(x_i\), hence is a
universal homeomorphism. In particular, \(B_{N,s}\) is integral.

For \(N\geq1\), only the term with \(j=1\) in \eqref{eq:BN}
contributes to the FW-differential on \(B_{N,s}\).
Indeed, \(\omega(u_{i0}^{p^N})=0\), and the correction terms
for addition in \eqref{eq:fw-rules} vanish modulo \(\pi\).
Thus on \(B_{N,s}\) we have
\begin{equation}\label{eq:BN-FW}
 b_N^*\omega(\pi)=\omega(\pi),\qquad
 b_N^*\omega(x_i)=u_{i1}^{p^N}\omega(\pi).
\end{equation}

Thus, at every geometric point of \(B_{N,s}\),
the pullback on FW-cotangent spaces is determined
by a single linear form.
At the geometric generic point, this linear form
is nonzero on every line in \(\Delta\).

To apply Lemma~\ref{lem:indexone-ram}\textup{(ii)}, we still need a perfect residue field.
This is why we pass to the limit in \(N\).
We will then return to a finite stage using
Lemma~\ref{lem:finite-stage-ram}.

Let \(\xi_N\) be the generic point of \(B_{N,s}\) and put
\[
 A_N=\OO^h_{B_N,\xi_N},\qquad K_N=\Frac A_N.
\]
Since the residues of the \(x_i\) form a \(p\)-basis of \(\kappa\),
we have
\[
 A_N/(\pi)=\kappa^{1/p^N}(u_{ij}\mid 1\leq i\leq m,\ 1\leq j\leq N).
\]
Writing \(u'_{ij}\) for the coordinates on \(B_{N+1}\), define
\(B_{N+1}\to B_N\) over \(X\) by
\[
 u_{ij}=
 \begin{cases}
  (u'_{ij})^p & j<N,\\
  (u'_{iN})^p+\pi u'_{i,N+1} & j=N.
 \end{cases}
\]
These morphisms are dominant on the special fibres and induce
local inclusions
\[
 \OO_K=A_0\hookrightarrow A_1\hookrightarrow A_2\hookrightarrow\cdots
\]
with common uniformizer \(\pi\). By Lemma~\ref{lem:finite-stage-ram},
\(A_\infty=\bigcup_N A_N\) is a henselian discrete valuation ring
with fraction field \(K_\infty=\bigcup_N K_N\).
Its residue field is perfect, since every element of \(A_N/(\pi)\)
becomes a \(p\)-th power in \(A_{N+1}/(\pi)\).

\begin{lemma}\label{lem:finiteN}
The extension \(LK_\infty/K_\infty\) is totally ramified of
degree \(|G|\). For all sufficiently large \(N\), the same holds
for \(LK_N/K_N\), and
\[
 i_{LK_N/K_N}(\sigma)=i_{LK_\infty/K_\infty}(\sigma)
 \qquad(1\ne\sigma\in G).
\]
\end{lemma}

\begin{proof}
Since \(\OO_K\to A_\infty\) factors through \(A_1\),
\eqref{eq:BN-FW} for \(N=1\) gives the following description
of \eqref{eq:FW-trait} for \(K_\infty/K\).
\[
 a\omega(\pi)+\sum_i b_i\omega(x_i)
 \longmapsto
 \Bigl(a+\sum_i b_i u_{i1}^{p}\Bigr)\omega(\pi)
 \qquad(a,b_i\in\overline\kappa).
\]
Here the \(u_{i1}\) are the residues of the coordinates on \(B_1\).
They are algebraically independent over \(\overline\kappa\), so
the map is nonzero on every line in \(\Delta\).
The first assertion follows from Lemma~\ref{lem:indexone-ram}\textup{(ii)}
and the second from Lemma~\ref{lem:finite-stage-ram}.
\end{proof}

\subsection{The Eisenstein locus}\label{sub:exceptional}

Fix \(N\geq1\) as in Lemma~\ref{lem:finiteN} and write
\[
 \alpha\colon\widetilde B_N\longrightarrow B_N
\]
for the normalization of \(B_N\) in
\(Y_\eta\times_{X_\eta}B_{N,\eta}\). It is finite by excellence.
Let \(M\subseteq B_{N,s}\) be the locus of points \(b\) where
the \(\OO_{B_N,b}\)-algebra \((\alpha_*\OO_{\widetilde B_N})_b\)
is not of Eisenstein type with respect to \((\pi)\).

By Lemma~\ref{lem:Eis}, a point \(b\in B_{N,s}\) lies outside
\(M\) if and only if, on an open neighbourhood of \(b\) in
\(B_N\), the morphism \(\alpha\) is given by an equation
\begin{equation}\label{eq:goodmodel}
 z^n+\pi(a_{n-1}z^{n-1}+\cdots+a_0)=0,
 \qquad n=|G|,\quad a_i\in\OO_{B_N},\quad a_0\in\OO_{B_N}^\times.
\end{equation}
 Thus \(M\) is closed. We give it the reduced structure.

\begin{lemma}\label{lem:goodpoint}
For every \(\bar b\in M_{\bar\xi}(\overline\kappa)\), there exists
a line \(\delta\in\Delta\) such that
\[
 \delta\subseteq\ker\bigl(E_{X,\bar\xi}
     \xrightarrow{b_N^*} E_{B_N,\bar b}\bigr).
\]
\end{lemma}

\begin{proof}
Let \(\bar b\colon\Spec\overline\kappa\to B_{N,s}\) be a point
over \(\bar\xi\) and suppose that \(b_N^*\) is nonzero on every
line in \(\Delta\).
We show that the image \(b\) of \(\bar b\) in \(B_{N,s}\)
lies outside \(M\).

Put \(A=\OO_{B_N,b}\). We apply
Proposition~\ref{prop:localcriterion} to the two traits
\[
 \xymatrix@C=2.6em{
 \Spec A_N\ar[r]&\Spec A&\Spec D_0\ar[l]
 }
 \qquad
 D_0=R\otimes_{W(k)}W(\overline\kappa), 
\]
where the map $A\to D_0$ is constructed as follows. The
 smoothness of $B_N$ over $S$ gives a lift of \(\bar b\) as in the diagram
\[
 \xymatrix@C=3.4em@R=1.8em{
 \Spec\overline\kappa\ar[r]^-{\bar b}\ar@{^{(}->}[d]&B_N\ar[d]\\
 \Spec D_0\ar@{-->}[ur]\ar[r]&S .
 }
\]
This gives a local homomorphism \(A\to D_0\).

Put \(K'=\Frac D_0\). We have 
\[
 E_{X,\bar\xi}\xrightarrow{b_N^*}E_{B_N,\bar b}
 \longrightarrow E_{D_0,\overline \kappa}=\overline\kappa\,\omega(\pi).
\]
By \eqref{eq:BN-FW} the first arrow has image
\(\overline\kappa\,\omega(\pi)\), on which the second arrow is
an isomorphism. Thus the composite is nonzero on every line
in \(\Delta\).

By Lemmas~\ref{lem:finiteN} and~\ref{lem:indexone-ram}\textup{(ii)},
the pullbacks of \(Y_\eta\) to the generic points of the two
traits are the spectra of totally ramified \(G\)-extensions
\(LK_N/K_N\) and \(LK'/K'\).
Moreover, for \(1\ne\sigma\in G\),
\[
 i_{LK_N/K_N}(\sigma)
 =i_{LK_\infty/K_\infty}(\sigma)
 =i_{LK'/K'}(\sigma).
\]
The first equality follows from Lemma~\ref{lem:finiteN}.
For the second we apply Lemma~\ref{lem:indexone-ram}\textup{(ii)}
to \(K_\infty\) and \(K'\), both of which have perfect residue fields.

The pullback of \(Y_\eta\) to \(\Spec A[1/\pi]\) is connected
since it is finite \'etale and remains connected over \(K_N\). Proposition~\ref{prop:localcriterion} now shows that
\((\alpha_*\OO_{\widetilde B_N})_b\) is of Eisenstein type.
\end{proof}

\subsection{Construction of \texorpdfstring{\(\Sigma\)}{Sigma}}\label{sub:cone}

We use Lemma~\ref{lem:goodpoint} to define the geometric
generic fibre of \(\Sigma\). Put
\[
 \Delta_M=\{L_{X,\bar\xi}\}\cup
 \bigl\{\delta\in\Delta\mid
 \delta\subseteq K_{b_N}(\bar b)
 \text{ for some }\bar b\in M_{\bar\xi}(\overline\kappa)\bigr\}.
\]
By the Galois equivariance of the characteristic forms
\cite[Corollary~4.3.4(2) and (4.20)]{Graded}, \(\Delta\) is stable under \(\operatorname{Gal}(\overline\kappa/\kappa)\). 
This implies that the subset
\(\Delta_M\) is also Galois stable.

Let \(\Sigma\subseteq E_X\) be the closed cone containing the zero
section and such that \(\PP(\Sigma)\) is the closure of the image
of \(\Delta_M\) in \(\PP(E_X)\). Then \(L_X\subseteq \Sigma\).
By construction we have, as sets,
\begin{equation}\label{eq:cone-fibre}
 \PP(\Sigma)_{\bar\xi}=\Delta_M,\qquad
 \Sigma_{\bar\xi}=\bigcup_{\delta\in\Delta_M}\delta
 \subseteq\bigcup_{\delta\in\Delta}\delta.
\end{equation}
This proves Proposition~\ref{prop:detecting-regularity}\textup{(2)}.
Give \(\PP(\Sigma)\) the reduced structure. Since \(\PP(\Sigma)\to X_s\)
is proper with finite generic fibre, we may shrink \(X\)
around \(\xi\) so that this morphism is finite.

\begin{lemma}\label{lem:cone-good}
After further shrinking \(X\) around \(\xi\), the following implication holds for every $b\in B_{N,s}$. 
\[
 b_N\text{ is }\Sigma\text{-transversal at }b
 \quad\Longrightarrow\quad b\notin M. 
\]
\end{lemma}

\begin{proof}
Let \(U\subseteq B_{N,s}\) be the open locus where \(b_N\) is \(\Sigma\)-transversal. By Lemma~\ref{lem:goodpoint} and \eqref{eq:cone-fibre},
every \(\bar b\in M_{\bar\xi}(\overline\kappa)\) satisfies
\[
 \PP(K_{b_N}(\bar b))\cap\PP(\Sigma)_{\bar\xi}\ne\varnothing.
\]
Thus \((U\cap M)_{\bar\xi}\) has no \(\overline\kappa\)-point
and hence is empty. The constructible subset
\(b_N(U\cap M)\subseteq X_s\) therefore misses \(\xi\).
Removing its closure from \(X\) proves the assertion.
\end{proof}

\subsection{Construction of the finite flat cover}\label{sub:lift}

\begin{proof}[Proof of Proposition~\ref{prop:detecting-regularity}]
It remains to prove \textup{(1)} for \(\Sigma\) constructed above. Let \(h\colon W\to X\) be \(\Sigma\)-transversal with \(W\)
regular. Fix a closed point \(w\in W_s\) and put \(x=h(w)\).
Since \(L_X\subseteq \Sigma\), we have
\[
 0\ne h^*\omega(\pi)=\omega(\pi)\quad\text{in }E_{W,w}.
\]
Thus \(\pi\notin\m_{W,w}^2\). Since \(W\) is regular, it is flat over \(S\) at \(w\) and \(W_s\) is regular at \(w\). As \(k\) is perfect, \(W\) is smooth over \(S\) near \(w\).

We will construct a commutative diagram
\[
 \xymatrix@C=3em@R=1.6em{
 T\ar[r]^u\ar[d]_g&B_N\ar[d]^{b_N}\\
 W\ar[r]^-h&X
 }
\]
with \(g\) finite flat of \(p\)-power degree, \(T\) smooth over
\(S\) and \(u(T_s)\cap M=\varnothing\).

\smallskip
\noindent\emph{Construction of $T\to W$.}
By \(\Sigma\)-transversality, \(h^*\delta\) is a line for every
\(\delta\in\PP(\Sigma)_x\). Since \(\PP(\Sigma)_x\) is finite and \(k\)
is infinite, we may choose a linear form \(\mu\colon E_{W,w}\to k\)
nonzero on all these lines. As \(L_{X,x}\in\PP(\Sigma)_x\), we may
scale \(\mu\) so that
\begin{equation}\label{eq:choose-mu}
 \mu(\omega(\pi))=1,\qquad
 \mu|_{h^*\delta}\ne0\quad(\delta\in\PP(\Sigma)_x).
\end{equation}

Shrinking \(W\) around \(w\), we may assume that \(W\) is affine
with \'etale coordinates \(y_1,\ldots,y_a\) over \(S\).
Choose \(c_l\in R\) with \(\bar c_l^{\,p}=\mu(\omega(y_l))\).
For \(0\leq j\leq N\), define \(g_j\colon W_j\to W\)
by the cartesian square
\[
 \xymatrix@C=4.5em@R=1.8em{
 W_j\ar[r]^-{(v_l)}\ar[d]_{g_j}
 &\A_S^a\ar[d]^{(v_l)\mapsto(v_l^{p^j})}\\
 W\ar[r]_-{(y_l-\pi c_l)}&\A_S^a .
 }
\]
Both horizontal morphisms are \'etale. Thus \(W_j\) is smooth
over \(S\) and \(g_j\) is finite flat of degree \(p^{aj}\).
Put \(T=W_N\) and \(g=g_N\).
Since \(g_s\) is a universal homeomorphism, there is a unique
point \(t\in T_s(k)\) over \(w\).

By \eqref{eq:fw-rules}, we have on \(T_s\)
\[
 g^*y_l=v_l^{p^N}+\pi c_l
 \quad\Longrightarrow\quad
 g^*\omega(y_l)=\bar c_l^{\,p}\omega(\pi).
\]
Together with \eqref{eq:choose-mu}, this gives a commutative
diagram
\[
 \xymatrix@C=3.4em@R=1.5em{
 E_{X,x}\ar[r]^-{h^*}&E_{W,w}\ar[r]^-{g^*}\ar[d]_\mu&E_{T,t}\\
 &k\ar[ur]_{1\mapsto\omega(\pi)}&
 }
\]
in which the diagonal arrow is injective. Hence \(hg\) is \(\Sigma\)-transversal at \(t\).

\smallskip
\noindent\emph{Lifting \(hg\) to \(B_N\).}
We claim that for every \(f\in\OO(W)\) and \(0\leq j\leq N\)
we can write
\begin{equation}\label{eq:expand-on-W}
 g_j^*f=\sum_{r=0}^j\pi^r u_r^{p^{j-r}},
 \qquad u_r\in\OO(W_j).
\end{equation}
This is clear for \(j=0\). For the induction step, the transition
\(W_{j+1}\to W_j\) is given by \(v_l=(v'_l)^p\).
Since \(W_{j,s}\to\A_k^a\) is \'etale, its relative Frobenius
is an isomorphism. Thus, as \(k\) is perfect,
\[
 \OO(W_{j,s})=\OO(W_{j,s})^p[v_1,\ldots,v_a].
\]
Consequently every function on \(W_{j,s}\) pulls back to a
\(p\)-th power on \(W_{j+1,s}\).
Since \(W_{j+1}\) is affine, we can choose \(u'_r\in\OO(W_{j+1})\)
such that
\[
 u_r\equiv(u'_r)^p\pmod\pi
 \qquad(0\leq r\leq j)
\]
where we use the same notation for \(u_r\) and its pullback.
Since \(p\in\pi R\), the binomial theorem gives
\[
 b\equiv c\pmod{\pi^d}
 \quad\Longrightarrow\quad b^p\equiv c^p\pmod{\pi^{d+1}}
 \qquad(d\geq1).
\]
It follows that
\[
 g_{j+1}^*f
 =\sum_{r=0}^j\pi^r u_r^{p^{j-r}}
 \equiv\sum_{r=0}^j\pi^r(u'_r)^{p^{j+1-r}}
 \pmod{\pi^{j+1}}.
\]
Writing the difference as \(\pi^{j+1}u'_{j+1}\) proves
\eqref{eq:expand-on-W} for \(j+1\).

Applying \eqref{eq:expand-on-W} to \(f=h^*x_i\) and \(j=N\)
gives the dashed arrow in the diagram
\[
 \vcenter{\hbox{\(\xymatrix@C=2.8em@R=1.8em{
 T\ar@{-->}[r]^u\ar[d]_g\ar@/^1.5pc/[rr]^{(u_{ir})}
 &B_N\ar[d]^{b_N}\ar[r]&\A_S^{m(N+1)}\ar[d]\\
 W\ar[r]^-h&X\ar[r]^-{(x_i)}&\A_S^m
 }\)}}\qquad
 g^*h^*x_i=\sum_{r=0}^N\pi^r u_{ir}^{p^{N-r}}.
\]
Since \(hg=b_Nu\), we have
\[
 K_{b_N}(u(t))\subseteq K_{hg}(t).
\]
Thus \(b_N\) is \(\Sigma\)-transversal at \(u(t)\), so
\(u(t)\notin M\) by Lemma~\ref{lem:cone-good}.
As \(g_s\) is a universal homeomorphism, the closed subset
\(g_s(u_s^{-1}(M))\) of \(W_s\) does not contain \(w\).
Removing it from \(W\), we obtain \(u(T_s)\cap M=\varnothing\).

\smallskip
\noindent\emph{The normalization of \(T\).}
Consider the cartesian square
\[
 \xymatrix@C=3em@R=1.6em{
 T\times_{B_N}\widetilde B_N\ar[r]\ar[d]
 &\widetilde B_N\ar[d]^\alpha\\
 T\ar[r]^-u&B_N .
 }
\]
Since \(u(T_s)\cap M=\varnothing\) and \(T\) is smooth over \(S\), the left vertical morphism is of Eisenstein type along \(T_s\) by \eqref{eq:goodmodel} and Lemma~\ref{lem:Eis}. Hence
\[
 \widetilde T\simeq T\times_{B_N}\widetilde B_N
\]
is regular and
\[
 (\widetilde T_s)_{\red}\iso T_s.
\]
This proves \textup{(1)}.
\end{proof}

\begin{remark}
The construction of the tower \((B_N)_{N\geq0}\) in
\S\ref{sub:expansions} was inspired by Borger's explicit
description of the moduli of residual perfection
\cite[\S1, especially Construction~1.7]{Borger}.
\end{remark}

\begin{proof}[Proof of Theorem~\ref{thm:generic}]
By Lemma~\ref{lem:L-tr} and Proposition~\ref{prop:detecting-regularity}\textup{(1)},
\(j_!\LL\) is microsupported on \(\Sigma\).
The assertion follows from
Proposition~\ref{prop:detecting-regularity}\textup{(2)}.
\end{proof}

\IfFileExists{references.bib}{%
  \bibliographystyle{amsalpha}
  \bibliography{references}

\begin{thebibliography}{AGV73}

\bibitem[AGV73]{SGA}
M.~Artin, A.~Grothendieck, and J.-L. Verdier (eds.), \emph{Th{\'e}orie des
  topos et cohomologie {\'e}tale des sch{\'e}mas ({SGA}~4), {Tome}~3}, Lecture
  Notes in Math., vol. 305, Springer, Berlin, 1973.

\bibitem[AS02]{AS}
A.~Abbes and T.~Saito, \emph{Ramification of local fields with imperfect
  residue fields}, Amer. J. Math. \textbf{124} (2002), no.~5, 879--920.

\bibitem[Bei16]{Beilinson}
A.~Beilinson, \emph{Constructible sheaves are holonomic}, Selecta Math. (N.S.)
  \textbf{22} (2016), no.~4, 1797--1819.

\bibitem[Bor04]{Borger}
J.~M. Borger, \emph{Conductors and the moduli of residual
perfection}, Math. Ann. \textbf{329} (2004), no.~1, 1--30.

\bibitem[ILO14]{Gabber}
L.~Illusie, Y.~Laszlo, and F.~Orgogozo (eds.), \emph{Travaux de {Gabber} sur
  l'uniformisation locale et la cohomologie {\'e}tale des sch{\'e}mas
  quasi-excellents}, Ast{\'e}risque, vol. 363--364, Soc. Math. France, Paris,
  2014.

\bibitem[Sai17]{CC}
T.~Saito, \emph{The characteristic cycle and the singular support of a
  constructible sheaf}, Invent. Math. \textbf{207} (2017), no.~2, 597--695.

\bibitem[Sai22a]{SS}
\bysame, \emph{Cotangent bundle and microsupports in the mixed characteristic
  case}, Algebra Number Theory \textbf{16} (2022), no.~2, 335--368.

\bibitem[Sai22b]{FW}
\bysame, \emph{{Frobenius--Witt} differentials and regularity}, Algebra Number
  Theory \textbf{16} (2022), no.~2, 369--391, numbering as in
  \href{https://arxiv.org/abs/2008.04728v5}{arXiv:2008.04728v5}.

\bibitem[Sai23]{Graded}
\bysame, \emph{Graded quotients of ramification groups of local fields with
  imperfect residue fields}, Amer. J. Math. \textbf{145} (2023), no.~5,
  1389--1464.

\bibitem[Sai26]{Relative}
\bysame, \emph{On singular supports in mixed characteristic}, Regulators {V}
  (F.~Binda, J.~I. Burgos~Gil, J.~Lewis, D.~Patel, and G.~Pearlstein, eds.),
  Contemp. Math., vol. 842, Amer. Math. Soc., Providence, RI, 2026, numbering
  as in \href{https://arxiv.org/abs/2501.07965v2}{arXiv:2501.07965v2},
  pp.~213--260.

\bibitem[Ser62]{Serre}
J.-P. Serre, \emph{Corps locaux}, Actualit{\'e}s Sci. Indust., vol. 1296,
  Hermann, Paris, 1962.

\end{thebibliography}
}{%

\providecommand{\bysame}{\leavevmode\hbox to3em{\hrulefill}\thinspace}

}

\end{document}